\pdfoutput=1
\documentclass[journal]{new-aiaa}
\usepackage[utf8]{inputenc}
\usepackage{textcomp}
\usepackage{graphicx}
\usepackage{float}\usepackage{xcolor}
\usepackage{amsmath, mathtools}\usepackage{bm}
\usepackage{tikz}
\usepackage{longtable,tabularx}
\definecolor{oiblue}{HTML}{0072B2}
\definecolor{oigray}{HTML}{999999}
\definecolor{oiverm}{HTML}{D55E00}
\definecolor{oiorange}{HTML}{E69F00}

\newcommand{\bunken}[1]{Ref.~[\citenum{#1}]}

\title{Scenario-Based Stochastic Optimal Control of Low-Thrust Trajectories Against Multiple Missed-Thrust Events}

\author{Masato Shibukawa\footnote{Ph.D. Student, Department of Space and Astronautical Science; shibukawa.masato@ac.jaxa.jp (Corresponding Author).}}
\affil{The Graduate University for Advanced Studies, SOKENDAI, Sagamihara, Kanagawa 252-5210, Japan}
\author{Shinsuke Koyama\footnote{Associate Professor, Department of Interdisciplinary Statistical Mathematics.}}
\affil{The Institute of Statistical Mathematics, Tachikawa, Tokyo 190-8562, Japan}
\author{Naoya Ozaki\footnote{Associate Professor, Department of Space Flight Systems.}}
\affil{Institute of Space and Astronautical Science, Japan Aerospace Exploration Agency, Sagamihara, Kanagawa 252-5210, Japan}

\begin{document}

\maketitle

\begin{abstract}
Missed-thrust events caused by spacecraft safe mode occur at random times and can degrade the trajectory or lead to mission failure.
Conventional designs rely on the designer's experience to anticipate the missed thrust and tend to produce conservative margins.
Existing optimal control methods avoid the combinatorial explosion of MTE scenarios only by considering a single MTE or by assuming linear dynamics and a Gaussian state distribution.
This paper proposed new algorithms for stochastic optimal control of low-thrust trajectories with multiple missed-thrust events by modeling the safe mode as a two-state Markov jump process.
The formulation embeds the resampling of representative states by arbitrary polynomial chaos into the dynamics.
The method handles any number of missed thrust events and generates robust trajectories without designer-specified predictions.
A double-integrator problem and a planar Earth--Mars transfer problem show that the method automatically introduces robustness margins.
Monte Carlo simulations show that the method is more robust and optimal than the duty cycle and the forced coast.
\end{abstract}

\section*{Nomenclature}

{\renewcommand\arraystretch{1.0}
\noindent\begin{longtable*}{@{}l @{\quad=\quad} l@{}}
$N_r$ & number of representative points\\
$n_x$ & dimensions of the state \\
$n_u$ & dimensions of the control \\
$l_k$ & stage cost function, $l_k: \mathbb{R}^{n_x} \times \mathbb{R}^{n_u} \to \mathbb{R}$ \\
$\varphi$ & terminal cost function, $\varphi: \mathbb{R}^{n_x} \to \mathbb{R}$ \\
$\boldsymbol{0}, \boldsymbol{1}$ & $n$-dimensional zero vector and all-ones vector \\
$\mathcal{Q}_{k+1}$ & map from the moments to its multidimensional quadrature rule \\
$\mathbb{E}[\cdot]$ & expectation \\
$\Pr(\cdot)$ & probability \\
$\odot$ & Hadamard (element-wise) product \\
$(\cdot)^{\otimes q}$ & $q$-fold tensor power \\
$\circ$ & composition of maps \\
\end{longtable*}}
 \section{Introduction}
Deep-space missions such as Hayabusa2~\cite{Nishiyama2020}, BepiColombo~\cite{Benkhoff2021} and Destiny$^{+}$~\cite{Ozaki2022DESTINY} use low-thrust propulsion to maximize their scientific return.
The small thrust extends a transfer to 1000 to 10000 hours thrusting.
This long thrusting makes low-thrust propulsion more prone than impulsive propulsion to thrust interruptions by safe-mode events, called missed-thrust events (MTEs)~\cite{JPL2014Dawn}.
Deviations due to MTEs cost additional propellant and flight time to recover, and an extreme deviation prevents arrival at the target.
Even mature propulsion technology leaves low-thrust missions exposed to MTEs.
Dawn experienced more than 15 MTEs~\cite{Rayman2017}.
A power fault delayed the arrival of BepiColombo at Mercury by one year~\cite{ESA2024a,ESA2024b}.
A pressure drop in the propellant feed system interrupted the thrust of Psyche for about 11 weeks~\cite{Psyche2025a,Psyche2025c}.
Imken et al.~\cite{Imken2018} compiled about 240 safe-mode records from 21 NASA deep-space missions and found that safe mode occurs with a probability of about 90\% within 1.5 years.
Safe mode is unlikely at any given moment but certain to occur over the multiyear duration of a deep-space mission.
This certainty requires a low-thrust trajectory that tolerates MTEs.

Past missions handled MTEs with heuristic design conditions such as a duty cycle and a forced coast~\cite{Rayman2006,Oh2008}.
The duty cycle caps the fraction of time spent thrusting, and the forced coast inserts mandatory coast arcs.
These conditions are practical but give no guarantee of optimality.

Studies that incorporate MTEs into trajectory optimization address this lack of optimality.
Olympio and Yam~\cite{OlympioYam2010} optimized a robust trajectory under missed-thrust margin constraints for a single MTE at a predetermined time.
McCarty and Grebow~\cite{McCarty2020} optimized a few recovery trajectories together with the reference trajectory, each branching from the start of a thrust arc and containing an MTE.
Venigalla et al.~\cite{Venigalla2022} formalized the margin against missed thrust as the missed thrust recovery margin (MTRM).
They optimized the nominal trajectory simultaneously with many recovery trajectories, each of which coasts after a forced shutdown at one of several epochs along the nominal trajectory.
Their multi-objective optimization maximizes the worst-case MTRM or bounds it from below while optimizing other quantities such as the arrival mass.
These methods design trajectories that tolerate MTEs and guarantee recovery in the worst case.
They require the designer to specify the time and duration of each MTE, and their worst-case design leads to conservative margins.

A stochastic model of MTEs removes the need to specify the timing and duration of each event~\cite{Imken2018, Rubinsztejn2021}.
Many studies apply stochastic optimal control to trajectory design under uncertainties~\cite{Geller2006, Ozaki2018, Okamoto2018, Ozaki2022, Benedikter2022,Oguri2022,Kumagai2025,Marmo2025, Greco2020,Greco2022, Boone2022, Boutselis2016,Aoyama2021}.
A direct solution of the stochastic optimal control problem under MTEs suffers from a combinatorial explosion of scenarios, whose number grows exponentially with the numbers of stages and MTEs.
Carpentier et al.~\cite{Carpentier2026} modeled the time and duration of each MTE with exponential distributions and minimized the expected fuel consumption subject to a lower bound on the probability of reaching the target.
Sekine et al.~\cite{Sekine2026} modeled MTEs with an exponential distribution and optimized the nominal and recovery trajectories simultaneously.
Their method iterates the robustness evaluation and correction of the nominal trajectory.
This iterative search is practical and scalable to diverse mission cases but does not guarantee optimality.
Shrivastava and Oguri~\cite{Shrivastava2025} modeled MTEs as a two-state Markov jump system.
They designed a control law of trajectory correction maneuvers for station-keeping on a near-rectilinear halo orbit.
Their design uses linear matrix inequalities to guarantee mean-square stability against multiple MTEs.
The same authors developed covariance steering, which controls the mean and covariance of the state, for Markov jump linear systems with sequential convex programming~\cite{Shrivastava2026}.
This covariance steering handles any number of MTEs but approximates the state distribution as Gaussian and assumes linear dynamics.
These methods avoid the specification of each MTE and the combinatorial explosion only by accepting a single MTE, no optimality guarantee, linear dynamics, or a Gaussian state distribution.
No previous study, to the authors' knowledge, has solved the stochastic optimal control problem under a probabilistic model of multiple MTEs without approximating the state distribution as Gaussian.

This paper proposes a scenario-based stochastic optimization method for low-thrust trajectories under multiple MTEs.
The method seeks a robust optimal trajectory, which this paper defines as a trajectory that minimizes the expected sum of the fuel consumption and the terminal error and thereby balances fuel efficiency and robustness against MTEs.
The main contribution is a resampling step that suppresses the combinatorial explosion of multiple MTEs.
The method branches the representative points of the non-Gaussian state distribution at every stage and resamples the branched states with arbitrary polynomial chaos (aPC)~\cite{Oladyshkin2012}.
The resampling keeps the number of representative points constant and preserves the raw moments, including the mean, covariance and higher moments.
Comparisons with the duty cycle and the forced coast show the applicability of the method to diverse missions.
 \section{Preliminaries}
\label{sec:preliminaries}

\subsection{Missed-Thrust Model of Safe Mode}
\label{sec:stochastic_safe_mode}
A spacecraft alternates between two modes: the nominal mode ($\mathrm{N}$), in which it thrusts, and safe mode ($\mathrm{S}$), in which it stops thrusting.
Let $U$ be the duration of the nominal mode, that is, the interval between safe-mode events, and $D$ the duration of safe mode.
Both durations are random variables.
This study represents the mode switching by a two-state Markov jump process, a continuous-time Markov chain.
The Markov jump process assumes memoryless durations in both modes, so it represents $U$ and $D$ by exponential distributions:
\begin{equation}
    \begin{aligned}
        f_{U}(t) &= \lambda_{U} \exp(-\lambda_{U} t) \\
        f_{D}(t) &= \lambda_{D} \exp(-\lambda_{D} t), \quad t \ge 0
    \end{aligned}
\end{equation}
where $\lambda_{U}$ and $\lambda_{D}$ are the transition rates from nominal mode to safe mode and from safe mode to nominal mode, respectively.

\begin{figure}[H]
    \centering
    \begin{minipage}[t]{0.48\linewidth}
        \centering
        \includegraphics[width=\linewidth]{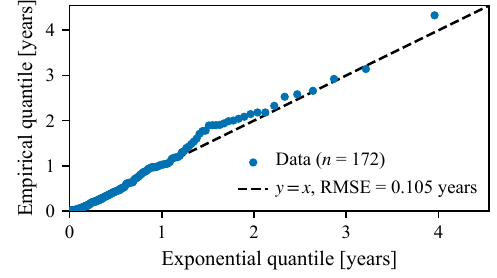}\\
        {\footnotesize (a) Safe-mode interval $U$}
    \end{minipage}
    \hfill
    \begin{minipage}[t]{0.48\linewidth}
        \centering
        \includegraphics[width=\linewidth]{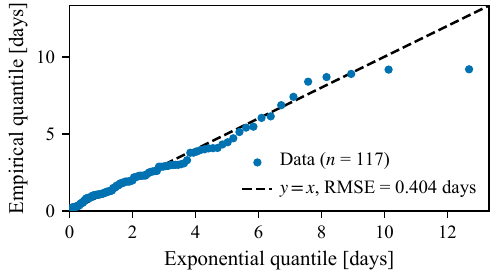}\\
        {\footnotesize (b) Safe-mode duration $D$}
    \end{minipage}

    \caption{Q--Q plots of the empirical safe-mode data and the fitted exponential distributions (based on the data of \protect\bunken{Imken2018}).}
    \label{fig:qqplot}
\end{figure}

Quantile--quantile (Q--Q) plots assess the exponential approximation by comparing the empirical distributions reported by Imken et al.\cite{Imken2018} with the fitted exponential distributions.
Figure~\ref{fig:qqplot} shows the Q--Q plots of $U$ and $D$, and Table~\ref{tab:exp_parameters} lists the transition rates obtained by maximum likelihood estimation.
The points lie on the dashed line $y = x$ if the exponential distribution reproduces the data.
\begin{table}[tb]
    \centering
    \caption{Estimated exponential distribution parameters for safe mode (based on the data of \protect\bunken{Imken2018}).}
    \begin{tabular}{lcc}
        \hline
        Parameter                & Transition rate $\lambda$ & Unit       \\
        \hline
        Safe-mode duration ($D$) & $0.43$  & day$^{-1}$ \\
        Safe-mode interval ($U$) & $1.48$  & year$^{-1}$ \\
        \hline
    \end{tabular}
    \label{tab:exp_parameters}
\end{table}

The optimal control problem divides time into stages of length $\Delta t$ (Section~\ref{sec:socp}).
Let $s_{k} \in \{0, 1\}$ be the mode at stage $k$, with $s_{k} = 1$ for nominal mode and $s_{k} = 0$ for safe mode.
The model neglects two or more mode switches within one stage, so the survival functions of the mode durations give the probabilities that the mode stays unchanged over one stage:
\begin{align}
    P_{\mathrm{NN}} & = \exp\!\left(-\lambda_{U}\frac{\Delta t}{365.25}\right)     \label{eq:markov_transition} \\
    P_{\mathrm{SS}} & = \exp\!\left(-\lambda_{D}\Delta t\right)
\end{align}
where $\Delta t$ is the stage length in days, $\mathrm{XY}$ denotes the transition from mode $\mathrm{X}$ to mode $\mathrm{Y}$, and the factor $1/365.25$ converts the unit of $\lambda_{U}$ from year$^{-1}$ to day$^{-1}$.
The switching probabilities are $P_{\mathrm{NS}} = 1 - P_{\mathrm{NN}}$ and $P_{\mathrm{SN}} = 1 - P_{\mathrm{SS}}$, and the transition probability matrix is
\begin{equation}
    \begin{aligned}
        \bm{\Pi}(\Delta t) &=
        \begin{bmatrix}
            P_{\mathrm{NN}} & P_{\mathrm{NS}} \\
            P_{\mathrm{SN}} & P_{\mathrm{SS}}
        \end{bmatrix} \\
        &\approx
        \begin{bmatrix}
            0.996 & 0.004 \\
            0.349 & 0.651
        \end{bmatrix},
        \qquad \Delta t = 1~\text{day}
    \end{aligned}
\end{equation}
The elements of $\bm{\Pi}$ indexed by the mode values are $\Pi_{ij} \coloneq \Pr(s_{k+1} = j \mid s_{k} = i)$, so that $\Pi_{11} = P_{\mathrm{NN}}$, $\Pi_{10} = P_{\mathrm{NS}}$, $\Pi_{01} = P_{\mathrm{SN}}$, and $\Pi_{00} = P_{\mathrm{SS}}$.

Let $P_{k}(s) \coloneq \Pr(s_{k} = s)$ be the probability that the spacecraft is in mode $s$ at stage $k$, and $P_{\mathrm{S},k} \coloneq P_{k}(0)$ the safe-mode probability.
The mode sequence is a Markov chain, so these probabilities propagate as
\begin{equation}
    P_{k+1}(j) = \sum_{i \in \{0,1\}} P_{k}(i)\,\Pi_{ij}, \qquad j \in \{0,1\}
    \label{eq:mode_probability_propagation}
\end{equation}
The situation at the start of the design gives the initial safe-mode probability $P_{\mathrm{S},0}$.
A design that starts thrusting in nominal mode uses $P_{\mathrm{S},0} = 0$.
A design that may start in safe mode, such as a redesign while the spacecraft waits for recovery, uses $P_{\mathrm{S},0} > 0$. Appendix \ref{sec:markov_jump_process} evaluates that the markov jump process is appropriate for the stochastic model of safe mode. \subsection{Stochastic Optimal Control Problem}
\label{sec:socp}
This study considers a discrete-time optimal control problem~\cite{Bertsekas2007}.
Let $\boldsymbol{x}_{k}\in \mathbb{R}^{n_x}$ be the state and $\boldsymbol{u}_{k} \in \mathbb{R}^{n_u}$ the control input at stage $k$, and let the dynamical system be
\begin{equation}
    \boldsymbol{x}_{k+1}= \bm{f}_{k}\!\left(\boldsymbol{x}_{k}, \boldsymbol{u}_{k}\right) \label{eq:dynamics_1}
\end{equation}
This study assumes $\bm{f}_{k}$ to be of class $C^{2}$ in $(\boldsymbol{x}_{k}, \boldsymbol{u}_{k})$.
A closed-loop control law $\mu_{k}$ gives the optimized command $\boldsymbol{v}_{k} \in \mathbb{R}^{n_u}$, not the control input $\boldsymbol{u}_{k}$, from the current state $\boldsymbol{x}_{k}$:
\begin{equation}
    \boldsymbol{v}_{k}= \mu_{k}(\boldsymbol{x}_{k})
\end{equation}
The control laws of all stages form the control policy $\pi = \{\mu_{k}\}_{k=0}^{N-1}$, where $N$ is the number of stages.

\begin{figure}[H]
    \centering
    \includegraphics[width=0.9\linewidth]{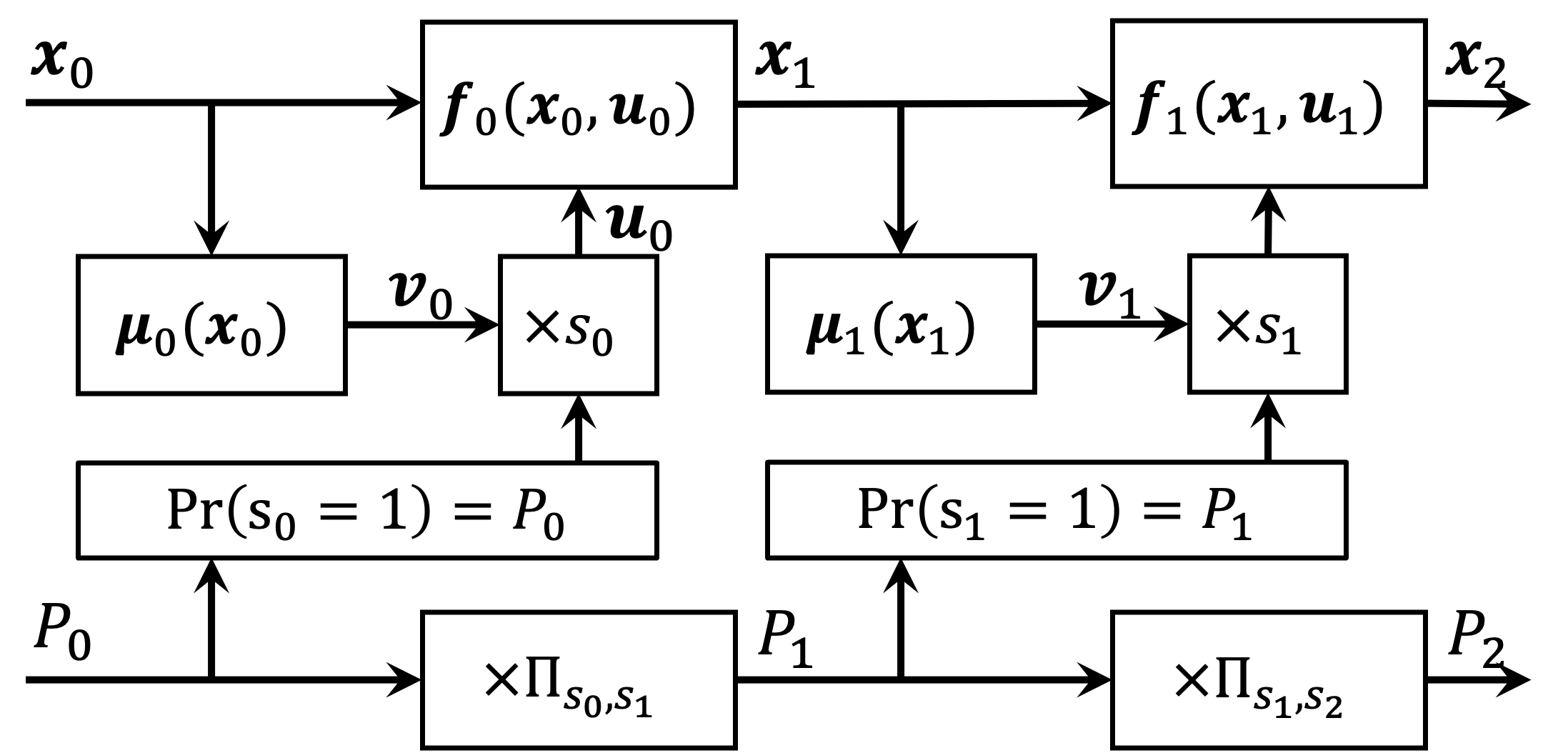}
    \caption{Propagation of one realization from stage 0 to stage 2: control law, mode gating, and dynamics (top) and propagation of the realization probability (bottom).}
    \label{fig:socp_block}
\end{figure}

The mode $s_{k}$ of Section~\ref{sec:stochastic_safe_mode} switches the control input $\boldsymbol{u}_{k} = s_{k}\boldsymbol{v}_{k}$ between the command in nominal mode ($s_{k} = 1$) and zero in safe mode ($s_{k} = 0$).
A constant mode within each stage restricts every safe-mode event to an integer number of stages.
Figure~\ref{fig:socp_block} shows the propagation of one realization from stage 0 to stage 2.

The stochastic optimal control problem minimizes the expected cost $J$ over the control policy $\pi$:
\begin{equation}
    J(\boldsymbol{x}_{0},\pi) \;=\; \mathbb{E}\!\left[ \sum_{k=0}^{N-1}l_{k}(\boldsymbol
    {x}_{k},\boldsymbol{u}_{k}) \;+\; \varphi(\boldsymbol{x}_{N}) \right] \label{eq:stochastic_objective}
\end{equation}
where $l_{k}$ is the stage cost and $\varphi$ is the terminal cost.
The constraints are
\begin{align}
    \boldsymbol{x}_{k+1} & = \bm{f}_{k}(\boldsymbol{x}_{k},\boldsymbol{u}_{k}), &  & k \in \mathbb{N}_{N-1} \label{eq:stochastic_dyn}    \\
    \boldsymbol{u}_{k}   & = s_{k}\boldsymbol{v}_{k},                      &  & k \in \mathbb{N}_{N-1}                              \\
    P_{k+1}(j)  & = \sum_{i \in \{0,1\}} P_{k}(i)\,\Pi_{ij},   &  & k \in \mathbb{N}_{N-1},\ j \in \{0,1\} \label{eq:stochastic_prob} \\
    s_{k}                & \sim \mathrm{Bernoulli}(1-P_{\mathrm{S}, k}),                 &  & k \in \mathbb{N}_{N} \label{eq:stochastic_noise}       \\
    \boldsymbol{v}_{k}   & = \mu_{k}(\boldsymbol{x}_{k}),                &  & k \in \mathbb{N}_{N-1} \label{eq:stochastic_policy} \\
    \|\boldsymbol{u}_{k}\| & \le u_{\mathrm{UB}}, \quad &  & k \in \mathbb{N}_{N-1} \label{eq:stochastic_thrust_constraint}
\end{align}
where $\mathbb{N}_{n} \coloneq \{0, 1, \dots, n\}$ and $u_{\mathrm{UB}}$ is the upper bound on the thrust magnitude.
Equation~\eqref{eq:stochastic_prob} propagates the mode probabilities with the Markov jump process of Section~\ref{sec:stochastic_safe_mode}, starting from $P_{0}(0) = P_{\mathrm{S},0}$.
 \subsection{Quadrature Rule by Arbitrary Polynomial Chaos}
\label{subsec:fundamentals_apc}
The proposed method of Section~\ref{sec:proposed_method} approximates the distribution of the state dispersed by safe mode with a finite number of representative points and weights.
The state distribution after propagation through safe mode is in general non-Gaussian.
The quadrature rule of the moment-based arbitrary polynomial chaos (aPC)~\cite{Oladyshkin2012,Ahlfeld2016} gives the representative points and weights of such a non-Gaussian distribution from the raw moments of the sample set alone.

\subsubsection{Construction of Representative Points and Weights}
\label{subsec:multidim_apc}
The aPC chooses the representative points to approximately reproduce the moments of the propagated state distribution, including the mean, variance, and kurtosis.
An $n$-point quadrature rule approximates the expectation of a function $g$ of a random variable $\xi$ by a weighted sum over the quadrature points $\{\zeta_{h}\}_{h=1}^{n}$ with weights $\{w_{h}\}_{h=1}^{n}$:
\begin{equation}
    \mathbb{E}\!\left[g(\xi)\right] \approx \sum_{h=1}^{n} w_{h}\, g(\zeta_{h})
    \label{eq:gauss_quadrature_1d}
\end{equation}
The $N_s$ samples $\{y^{(i)}\}_{i=1}^{N_s}$ with normalized weights $\{\hat{\omega}_{i}\}_{i=1}^{N_s}$ ($\sum_{i}\hat{\omega}_{i} = 1$) that represent $\xi$ give the raw moments
\begin{equation}
    m_{q}= \sum_{i=1}^{N_s}\hat{\omega}_{i}\,\bigl(y^{(i)}\bigr)^{q},
    \qquad q = 0, 1, \dots, 2n
\end{equation}
where $m_{0} = 1$.
The raw moments form the Hankel matrix
\begin{equation}
    \bm{H} =
    \begin{bmatrix}
        m_{0} & m_{1}   & \cdots & m_{n}   \\
        m_{1} & m_{2}   &        & m_{n+1} \\
        \vdots  &           & \ddots &           \\
        m_{n} & m_{n+1} &        & m_{2n}
    \end{bmatrix}
\end{equation}
The Cholesky factorization below requires $\bm{H}$ to be positive definite.
The aPC regularizes $\bm{H}$ when its smallest eigenvalue $\lambda_{\min}(\bm{H})$ falls below the threshold $\varepsilon_{\mathrm{rel}}\, \sigma_{H}$: it adds $\varepsilon_{\mathrm{rel}}\, \sigma_{H} - \lambda_{\min}(\bm{H})$ to the diagonal elements.
The scale $\sigma_{H} = \max(1,\ \|\bm{H}\|_{\infty})$ and a prescribed relative margin $\varepsilon_{\mathrm{rel}} > 0$ set this threshold.
The Cholesky factorization of the Hankel matrix, $\bm{H} = \bm{R}^{\top} \bm{R}$, gives the upper triangular matrix
\begin{equation}
    \bm{R} =
    \begin{bmatrix}
        r_{11} & r_{12} & \cdots & r_{1,n+1}   \\
               & r_{22} & \cdots & r_{2,n+1}   \\
               &        & \ddots & \vdots      \\
               &        &        & r_{n+1,n+1}
    \end{bmatrix}
\end{equation}
The elements of $\bm{R}$ give the coefficients of the three-term recurrence of the polynomials orthogonal with respect to the distribution of $\xi$~\cite{Golub1969}:
\begin{equation}
    a_{j}= \frac{r_{j,j+1}}{r_{j,j}}- \frac{r_{j-1,j}}{r_{j-1,j-1}},
    \qquad
    b_{j}= \frac{r_{j+1,j+1}}{r_{j,j}}
\end{equation}
where the index $j$ runs over $1, \dots, n$ for $a_{j}$ and over $1, \dots, n-1$ for $b_{j}$, with $r_{0,0}=1$ and $r_{0,1}=0$.
The recurrence coefficients form the symmetric tridiagonal Jacobi matrix
\begin{equation}
    \bm{T} =
    \begin{bmatrix}
        a_{1} & b_{1}  &        &         &         &         \\
        b_{1} & a_{2}  & b_{2}  &         & \ddots  &         \\
              & b_{2}  & a_{3}  & b_{3}   &         &         \\
              &        & \ddots & \ddots  & \ddots  &         \\
              & \ddots &        & b_{n-2} & a_{n-1} & b_{n-1} \\
              &        &        &         & b_{n-1} & a_{n}
    \end{bmatrix}
\end{equation}
The quadrature point $\zeta_{h}$ is the $h$th eigenvalue of $\bm{T}$~\cite{Golub1969,Ahlfeld2016}.
The weight $w_{h}= v_{1,h}^{2}$ is the square of the first component of the corresponding unit eigenvector $\bm{v}_{h}$ ($\bm{T}\bm{v}_{h} = \zeta_{h}\bm{v}_{h}$, $\|\bm{v}_{h}\| = 1$).
The positive diagonal elements of the Cholesky factor give $b_{j} > 0$ and hence real and distinct eigenvalues of $\bm{T}$.
The quadrature points coincide with the zeros of the orthogonal polynomial of degree $n$.
The orthonormality of the eigenvectors makes the weights positive with unit sum.
The unregularized rule reproduces the raw moments up to order $2n-1$:
\begin{equation}
    \sum_{h=1}^{n} w_{h}\, \zeta_{h}^{q} = m_{q},
    \qquad q = 0, 1, \dots, 2n-1
    \label{eq:apc_1d_exactness}
\end{equation}
The regularized rule satisfies Eq.~\eqref{eq:apc_1d_exactness} for the regularized moments.

The $n_x$-dimensional trajectory state of position and velocity requires a multidimensional extension of the quadrature rule.
The tensor product~\cite{Olivares2022} of one-dimensional rules provides this extension for a random vector $\bm{\xi} = [\xi_{1}, \dots, \xi_{n_x}]^{\top}$ with mutually independent components.
The procedure above gives an $n$-point rule $\{\zeta_{d,h}, w_{d,h}\}_{h=1}^{n}$ for each component $\xi_{d}$.
The tensor product gives the $n^{n_x}$ points and weights indexed by the multi-index $\bm{h} = (h_{1}, \dots, h_{n_x}) \in \{1, \dots, n\}^{n_x}$:
\begin{equation}
    \bm{\zeta}^{(\bm{h})} = \left[\zeta_{1,h_{1}}, \dots, \zeta_{n_x,h_{n_x}}\right]^{\top},
    \qquad
    w^{(\bm{h})} = \prod_{d=1}^{n_x} w_{d,h_{d}}
    \label{eq:apc_tensor_product}
\end{equation}
These weights are positive and sum to one.
The tensor-product rule reproduces the mixed moments whose order in each component is at most $2n-1$.
This study defines the level of the rule as $l = n-1$, the number of representative points along each dimension minus one.
A rule of level $l = 2$, for example, places three points along each dimension and $3^{n_x}$ points in total.
Figure~\ref{fig:apc_resampling_demo}(a) shows the aPC representative points for a two-dimensional sample set.

\subsubsection{Decorrelation}
\label{subsec:whitening_apc}
The dynamics correlate the components of the trajectory state.
A loss of thrust in safe mode, for example, shifts both the position and the velocity of a realization and correlates their deviations.
The tensor-product rule assumes mutually independent components and cannot reproduce the covariance of a correlated sample set.
The aPC decorrelates the sample set, applies the quadrature rule of Section~\ref{subsec:multidim_apc}, and maps the resulting points back to the original coordinates.
A weighted sample set $\{\bm{x}^{(i)}\}_{i=1}^{N_s} \subset \mathbb{R}^{n_x}$ with normalized weights $\{\hat{\omega}_{i}\}_{i=1}^{N_s}$ has the weighted mean and covariance
\begin{equation}
    \begin{aligned}
        \bar{\bm{x}} & = \sum_{i=1}^{N_s} \hat{\omega}_{i}\, \bm{x}^{(i)} \\
        \bm{\Sigma} & = \sum_{i=1}^{N_s} \hat{\omega}_{i} \left(\bm{x}^{(i)} - \bar{\bm{x}}\right) \left(\bm{x}^{(i)} - \bar{\bm{x}}\right)^{\top}
    \end{aligned}
    \label{eq:apc_mean_cov}
\end{equation}
The eigendecomposition $\bm{\Sigma} + \epsilon_{\Sigma}\bm{I} = \bm{Q}\bm{\Lambda}\bm{Q}^{\top}$ provides the principal axes for the decorrelation, where $\epsilon_{\Sigma} > 0$ is a small regularization constant, $\bm{Q}$ is an orthogonal matrix, and $\bm{\Lambda}$ is a positive diagonal matrix.
The transformation to the decorrelated coordinates rotates the samples onto the principal axes and scales them to unit variance:
\begin{equation}
    \bm{z}^{(i)} = \bm{\Lambda}^{-1/2} \bm{Q}^{\top} \left(\bm{x}^{(i)} - \bar{\bm{x}}\right)
    \label{eq:apc_whitening}
\end{equation}
The decorrelated samples have zero mean and the diagonal covariance $\bm{I} - \epsilon_{\Sigma}\bm{\Lambda}^{-1}$, which equals the identity matrix except for the regularization.

The quadrature rule of Section~\ref{subsec:multidim_apc} applied to the decorrelated sample set $\{\bm{z}^{(i)}\}_{i=1}^{N_s}$ with weights $\{\hat{\omega}_{i}\}_{i=1}^{N_s}$ gives the points $\bm{\zeta}^{(\bm{h})}$ and weights $w^{(\bm{h})}$ of Eq.~\eqref{eq:apc_tensor_product}.
The representative points are these points mapped back to the original coordinates:
\begin{equation}
    \bm{x}^{(\bm{h})} = \bar{\bm{x}} + \bm{Q}\bm{\Lambda}^{1/2} \bm{\zeta}^{(\bm{h})}
    \label{eq:apc_inverse_transform}
\end{equation}
The weights of the representative points remain $w^{(\bm{h})}$.
The vanishing cross terms of the tensor product for $n \ge 2$ let the points $\bm{\zeta}^{(\bm{h})}$ reproduce the zero mean and the diagonal covariance in the decorrelated coordinates.
The inverse transformation of Eq.~\eqref{eq:apc_inverse_transform} makes the representative points reproduce the mean and covariance of the original set.
Decorrelation does not guarantee independence.
The representative points reproduce the marginal moments along each decorrelated axis but in general not the higher-order mixed moments.

\begin{figure}[H]
    \centering
    \includegraphics[width=0.64\textwidth]{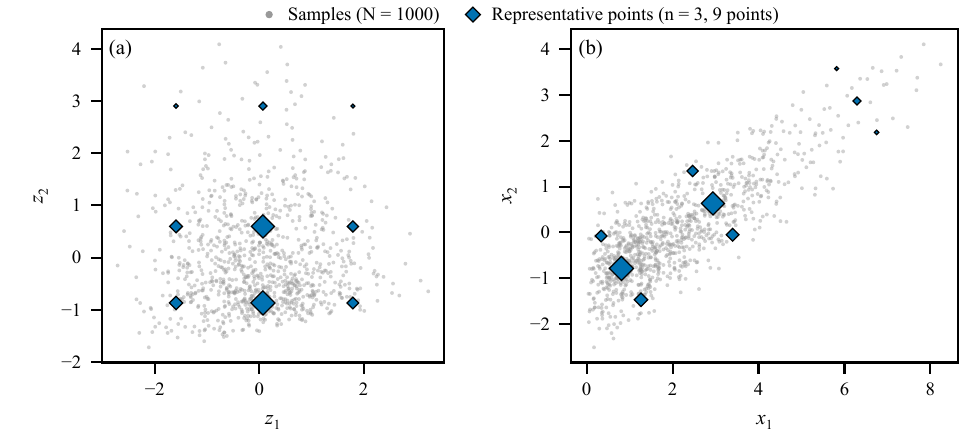}
    \caption{aPC representative points of a correlated two-dimensional sample set in (a) decorrelated and (b) original coordinates.
    The $N_s = 1000$ samples (gray dots) draw $x_1$ from a gamma distribution with shape    parameter 2 and scale parameter 1.
    Their coordinate $x_2$ is 0.8 times the standardized $x_1$ plus 0.6 times an independent standard normal variable, which gives a correlation coefficient of 0.83.}
    \label{fig:apc_resampling_demo}
\end{figure}

Figure~\ref{fig:apc_resampling_demo}(b) maps the $3^{2}=9$ representative points of the rule with $n=3$ back to the original coordinates.
Their marginal moments along each axis agree with those of the samples to within $10^{-13}$ up to order five.

 \section{Stochastic Optimal Control Method with Representative Points}
\label{sec:proposed_method}
Directly solving the stochastic optimal control problem of Eqs.~\eqref{eq:stochastic_objective}--\eqref{eq:stochastic_thrust_constraint} suffers from the number of safe-mode scenarios, which grows exponentially with the number of stages.
This study approximates the spacecraft state dispersed by safe mode with a finite number of representative points and converts the stochastic problem into a deterministic optimal control problem.

\subsection{Representative Points via Arbitrary Polynomial Chaos Approximation}
The first step of the proposed method places representative points of the state vector $\bm{x}_k$.
The representative points $\left\{\bm{\mathcal{X}}^{(i)}_k\right\}_{i=1}^{N_r}$ and their probability weights $\left\{\mathcal{W}^{(i)}_k\right\}_{i=1}^{N_r}$ represent the distribution of $\bm{x}_k$ at stage $k$.
The weights are positive and give the probability mass of each representative point.
The representative points approximate the statistical moments of $\bm{x}_k$ as
\begin{equation}
    \mathbb{E}
    \left[
        \bm{x}_k^{\otimes q}
    \right]
    \approx
    \sum_{i=1}^{N_r}
    \mathcal{W}^{(i)}_k
    \left(
        \bm{\mathcal{X}}^{(i)}_k
    \right)^{\otimes q}
    \label{eq:representative_moments}
\end{equation}
and the expectation of an arbitrary function $g$ of the state as
\begin{equation}
    \mathbb{E}
    \left[
        g(\bm{x}_k)
    \right]
    \approx
    \sum_{i=1}^{N_r}
    \mathcal{W}^{(i)}_k
    g\left(
        \bm{\mathcal{X}}^{(i)}_k
    \right)
    \label{eq:representative_expectation}
\end{equation}

Let us introduce matrices that stack the quantities of all representative points at stage $k$, so that the objective function, the propagation, and the constraints of Sections~\ref{sec:deterministic_objective}--\ref{sec:deterministic_constraint} act on all representative points at once.
The representative points $\bm{\mathcal{X}}^{(i)}_k$, the control inputs $\bm{\mathcal{U}}^{(i)}_k$, the commanded controls $\bm{\mathcal{V}}^{(i)}_k$ output by the policy, the mode labels $\mathcal{S}^{(i)}_k$, and the probability weights $\mathcal{W}^{(i)}_k$ form
\begin{align}
    \boldsymbol{X}_{k}
    &:=
    \left[
        \boldsymbol{\mathcal{X}}_{k}^{(1)}
        \;
        \boldsymbol{\mathcal{X}}_{k}^{(2)}
        \;
        \cdots
        \;
        \boldsymbol{\mathcal{X}}_{k}^{(N_r)}
    \right]
    \in
    \mathbb{R}^{n_x \times N_r}
    \\
    \boldsymbol{U}_{k}
    &:=
    \left[
        \boldsymbol{\mathcal{U}}_{k}^{(1)}
        \;
        \boldsymbol{\mathcal{U}}_{k}^{(2)}
        \;
        \cdots
        \;
        \boldsymbol{\mathcal{U}}_{k}^{(N_r)}
    \right]
    \in
    \mathbb{R}^{n_u \times N_r}
    \\
    \boldsymbol{V}_{k}
    &:=
    \left[
        \boldsymbol{\mathcal{V}}_{k}^{(1)}
        \;
        \boldsymbol{\mathcal{V}}_{k}^{(2)}
        \;
        \cdots
        \;
        \boldsymbol{\mathcal{V}}_{k}^{(N_r)}
    \right]
    \in
    \mathbb{R}^{n_u \times N_r}
    \\
    \boldsymbol{S}_{k}
    &:=
    \left[
        \mathcal{S}_{k}^{(1)}
        \;
        \mathcal{S}_{k}^{(2)}
        \;
        \cdots
        \;
        \mathcal{S}_{k}^{(N_r)}
    \right]
    \in
    \{0,1\}^{N_r}
    \\
    \boldsymbol{W}_{k}
    &:=
    \left[
        \mathcal{W}_{k}^{(1)}
        \;
        \mathcal{W}_{k}^{(2)}
        \;
        \cdots
        \;
        \mathcal{W}_{k}^{(N_r)}
    \right]
    \in
    \mathbb{R}^{N_r}
\end{align}
The matrix $\boldsymbol{X}_{k}$ is the representative-point set at stage $k$, and the sequence of $\boldsymbol{V}_{k}$ becomes the decision variable of the deterministic problem in Section~\ref{sec:deterministic_ocp}.
 \subsection{Conversion of the Objective Function}
\label{sec:deterministic_objective}
The linearity of expectation decomposes the objective function of Eq.~\eqref{eq:stochastic_objective} as
\begin{align}
    J(\bm{x}_0, \pi) & = \sum_{k=0}^{N-1}\mathbb{E}\big[\,l_{k}(\boldsymbol{x}_{k},\boldsymbol{u}_{k})\,\big] + \mathbb{E}\big[\,\varphi(\boldsymbol{x}_{N})\,\big]
    \label{eq:stochastic_objective_decomposed}
\end{align}
The proposed method approximates the two expectations with the representative points and probability weights of Section~\ref{sec:deterministic_dynamics} as
\begin{align}
    \mathbb{E}\big[\,l_{k}(\boldsymbol{x}_{k},\boldsymbol{u}_{k})\,\big] & \;\approx\;L_{k}(\bm{X}_{k}, \boldsymbol{U}_{k}) \nonumber \\
    & \;\coloneq\; \sum_{i=1}^{N_r}\mathcal{W}_{k}^{(i)}\, l_{k}\!\left(\boldsymbol{\mathcal{X}}_{k}^{(i)},\,\boldsymbol{\mathcal{U}}_{k}^{(i)}\right) \label{eq:stage_expectation} \\
    \mathbb{E}\big[\,\varphi(\boldsymbol{x}_{N})\,\big]
    & \;\approx\;\Phi(\boldsymbol{X}_{N}) \;\coloneq\; \sum_{i=1}^{N_r}\mathcal{W}_{N}^{(i)}\, \varphi\!\left(\boldsymbol{\mathcal{X}}_{N}^{(i)}\right) \label{eq:terminal_expectation}
\end{align}
Substituting Eqs.~\eqref{eq:stage_expectation} and \eqref{eq:terminal_expectation} into Eq.~\eqref{eq:stochastic_objective_decomposed} gives the deterministic objective function
\begin{align}
    J_D(\bm{X}_0, \mathbb{V}) & \coloneq \sum_{k=0}^{N-1}L_{k}(\bm{X}_{k}, \boldsymbol{U}_{k}) + \Phi(\boldsymbol{X}_{N})
    \label{eq:deterministic_objective}
\end{align}
where $\mathbb{V} \coloneq \{\boldsymbol{V}_k\}_{k=0}^{N-1}$ is the sequence of commanded controls.
 \subsection{Conversion of the Dynamics}
\label{sec:deterministic_dynamics}
\begin{figure}[H]
    \centering
    \begin{tikzpicture}[x=1cm, y=1cm, >=stealth, font=\small,
    nomline/.style={brdark, line width=0.6pt},
    safeline/.style={brdark, dash pattern=on 1.4pt off 1.0pt, line width=0.6pt}]
  \colorlet{brdark}{black!75}
  \def\brR{0.26}
  \def\brnom#1#2{\fill[brdark] (#1) circle ({\brR*sqrt(#2)});}
  \def\brsafe#1#2{\draw[brdark, line width=1.0pt, fill=white] (#1) circle ({\brR*sqrt(#2)});}

\draw[black!35, dashed, rounded corners=2pt] (0.85,1.95) rectangle (3.05,5.4);
  \draw[black!35, dashed, rounded corners=2pt] (3.85,1.95) rectangle (6.05,5.4);
  \node at (0.45,5.65) {Stage $k$};
  \node at (2.05,5.65) {Branching $\mathcal{B}_k$};
  \node at (3.55,5.65) {$k+1$};
  \node at (4.95,5.65) {$\mathcal{B}_{k+1}$};
  \node at (6.55,5.65) {$k+2$};
  \draw (0.85,5.9) -- (0.85,6.05) -- (6.05,6.05) -- (6.05,5.9);
  \node[above] at (3.45,6.05) {$\bm{F}_k = \mathcal{B}_k$, \ $\bm{F}_{k+1} = \mathcal{B}_{k+1}$ \ ($k+1 < t_b$)};

\brnom{0.55,4.0}{0.5}
  \node[below=1pt] at (0.55,3.78) {$\bm{\mathcal{X}}_k^{(1)}$};
  \node at (0.55,2.7) {$\vdots$};
  \node at (0.55,1.65) {$N_r$ points};

\draw[->, nomline] (0.78,4.0) -- (1.35,4.0);
  \fill[brdark] (1.4,4.0) circle (1.1pt);
  \draw[->, nomline] (1.4,4.0) -- (3.3,4.6);
  \draw[->, safeline] (1.4,4.0) -- (3.3,3.4);
  \node[above] at (1.05,4.02) {$\bm{f}_k$};
  \node[anchor=south] at (2.35,4.35) {$\mathcal{W}_k^{(1)}\Pi_{11}$};
  \node[anchor=north] at (2.35,3.65) {$\mathcal{W}_k^{(1)}\Pi_{10}$};
  \node at (1.95,2.6) {$\vdots$};

\brnom{3.55,4.6}{0.40}
  \brsafe{3.55,3.4}{0.10}
  \node at (3.55,2.6) {$\vdots$};
  \node at (3.55,1.65) {$2N_r$ points};

\draw[->, nomline] (3.78,4.6) -- (4.35,4.6);
  \fill[brdark] (4.4,4.6) circle (1.1pt);
  \draw[->, nomline] (4.4,4.6) -- (6.3,4.95);
  \draw[->, safeline] (4.4,4.6) -- (6.3,4.25);
  \node[above] at (4.05,4.62) {$\bm{f}_{k+1}$};
  \node[anchor=south] at (5.35,4.85) {$\mathcal{W}_{k+1}^{(1)}\Pi_{11}$};
  \node[anchor=north] at (5.3,4.38) {$\mathcal{W}_{k+1}^{(1)}\Pi_{10}$};
  \draw[->, safeline] (3.78,3.4) -- (4.35,3.4);
  \fill[brdark] (4.4,3.4) circle (1.1pt);
  \draw[->, nomline] (4.4,3.4) -- (6.3,3.75);
  \draw[->, safeline] (4.4,3.4) -- (6.3,3.05);
  \node at (4.95,2.4) {$\vdots$};

\brnom{6.55,4.95}{0.32}
  \brsafe{6.55,4.25}{0.08}
  \brnom{6.55,3.75}{0.04}
  \brsafe{6.55,3.05}{0.06}
  \node at (6.55,2.4) {$\vdots$};
  \node at (6.55,1.65) {$4N_r$ points};

\coordinate (brC) at (current bounding box.center);
  \node at (brC |- 0,1.1) {\tikz[baseline=-0.6ex]\fill[black!75] (0,0) circle (0.11);~nominal ($j=1$)\quad
    \tikz[baseline=-0.6ex]\draw[black!75, line width=1.0pt, fill=white] (0,0) circle (0.11);~safe ($j=0$)\quad
    marker area $\propto$ weight};
  \node at (brC |- 0,0.65) {\tikz[baseline=-0.6ex]\draw[->, >=stealth, black!75, line width=0.6pt] (0,0) -- (0.55,0);~nominal\quad
    \tikz[baseline=-0.6ex]\draw[->, >=stealth, black!75, dash pattern=on 1.4pt off 1.0pt, line width=0.6pt] (0,0) -- (0.55,0);~safe};
\end{tikzpicture}
 \caption{Scenario propagation by branching only ($k + 1 < t_b$): two consecutive branchings from stage $k$ to $k+2$.}
    \label{fig:branch_only}
\end{figure}
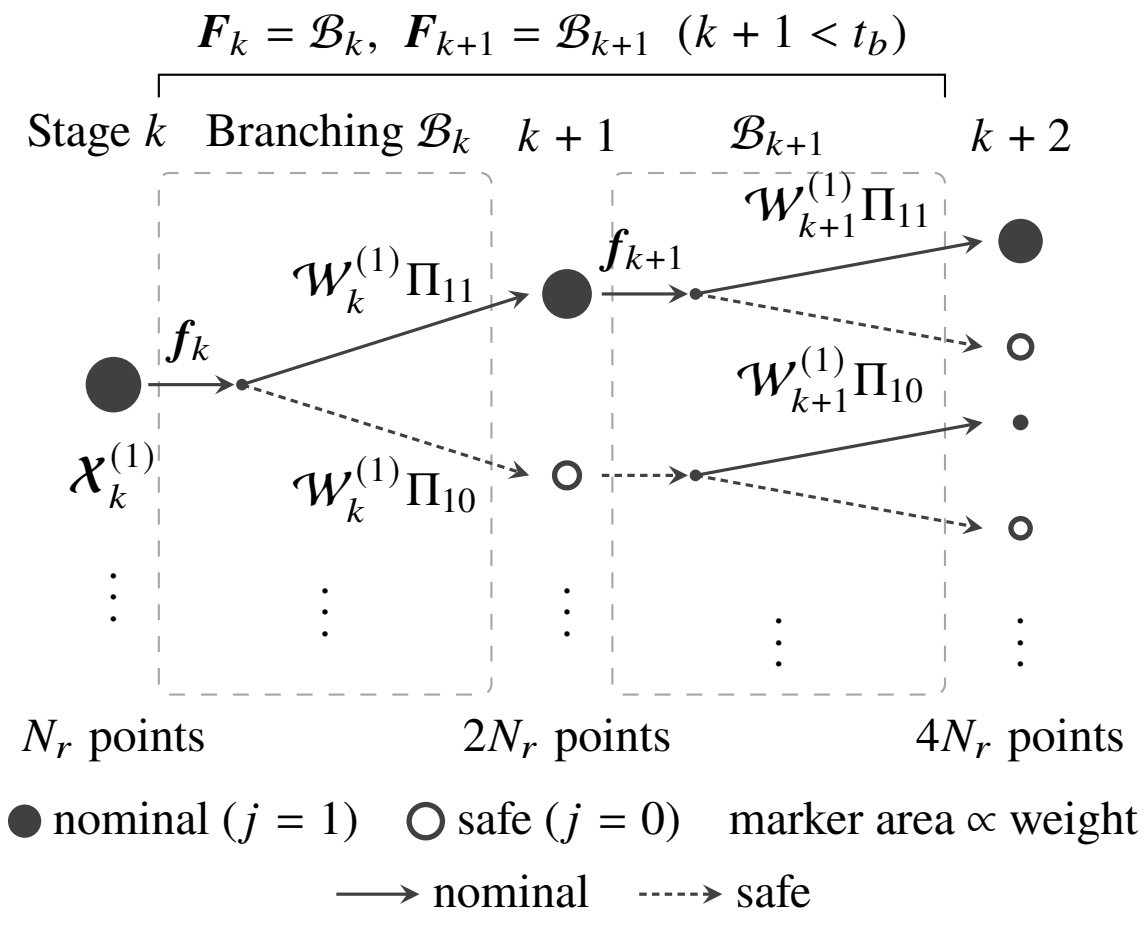

The proposed method converts the stochastic dynamics of Eq.~\eqref{eq:stochastic_dyn} into the deterministic dynamics
\begin{equation}
    \left(
        \boldsymbol{X}_{k+1},
        \boldsymbol{W}_{k+1},
        \boldsymbol{S}_{k+1}
    \right)
    =
    \boldsymbol{F}_{k}
    \left(
        \boldsymbol{X}_{k},
        \boldsymbol{V}_{k},
        \boldsymbol{W}_{k},
        \boldsymbol{S}_{k}
    \right)
    \label{eq:deterministic_propagation}
\end{equation}
which propagate the representative-point set to stage $k+1$.
The dynamics consist of a branching operator $\mathcal{B}_{k}$ and a resampling operator $\mathcal{R}_{k+1}$.
The branching operator propagates each point and updates the probability weights with the mode transition probability matrix $\bm{\Pi}$.
Each branching doubles the number of points, so the number grows as $2^{k}$.
The resampling operator bounds this growth by compressing the post-branching set of each mode with the moment-based aPC resampling of Section~\ref{subsec:fundamentals_apc}.
The map $\boldsymbol{F}_{k}$ applies only branching during the first $t_b$ stages and branching followed by resampling from stage $t_b$ onward:
\begin{equation}
\boldsymbol{F}_{k} =
\begin{cases}
    \mathcal{B}_{k}, & 0 \le k < t_b \\
    \mathcal{R}_{k+1} \circ \mathcal{B}_{k}, & t_b \le k
\end{cases}
\label{eq:branching_resampling_switch}
\end{equation}
The set at stage $t_b$ contains $2^{t_b}$ points, and the set at stage $t_b + 1$ is the first resampled set.
Every later set contains $n^{n_x}$ points per mode, where $n$ is the number of one-dimensional quadrature points.
Figure~\ref{fig:branch_only} shows two consecutive branchings for $k + 1 < t_b$, in which every branching doubles the number of points.

\begin{figure}[H]
    \centering
    \begin{tikzpicture}[x=1cm, y=1cm, >=stealth, font=\normalsize,
    nomline/.style={brdark, line width=0.7pt},
    safeline/.style={brdark, dash pattern=on 1.6pt off 1.2pt, line width=0.7pt},
    pbox/.style={draw=black!45, rounded corners=2pt},
    sbox/.style={draw=brdark, line width=0.7pt, minimum height=1.3cm, minimum width=8.3cm, inner sep=0pt}]
  \colorlet{brdark}{black!75}
\def\brR{0.34}
\def\brnom#1#2{\fill[brdark] (#1) circle ({\brR*sqrt(#2)});}
  \def\brsafe#1#2{\draw[brdark, line width=1.2pt, fill=white] (#1) circle ({\brR*sqrt(#2)});}
\def\brdnom#1#2{\pgfmathsetmacro\brA{\brR*sqrt(#2)*1.2533}\fill[brdark, shift={(#1)}] (0,\brA) -- (\brA,0) -- (0,-\brA) -- (-\brA,0) -- cycle;}
  \def\brdsafe#1#2{\pgfmathsetmacro\brA{\brR*sqrt(#2)*1.2533}\draw[brdark, line width=1.2pt, fill=white, shift={(#1)}] (0,\brA) -- (\brA,0) -- (0,-\brA) -- (-\brA,0) -- cycle;}

\draw[black!35, dashed, rounded corners=3pt] (1.4,0.85) rectangle (4.05,6.1);
  \draw[black!35, dashed, rounded corners=3pt] (4.25,0.85) rectangle (13.35,6.1);
  \node[font=\large] at (0.65,6.45) {Stage $k$};
  \node[font=\large] at (2.8,6.45) {Branching $\mathcal{B}_k$};
  \node[font=\large] at (8.8,6.45) {Resampling $\mathcal{R}_{k+1}$};
  \node[font=\large] at (14.55,6.45) {Stage $k+1$};
  \draw (1.4,6.8) -- (1.4,6.95) -- (13.35,6.95) -- (13.35,6.8);
  \node[above, font=\large] at (7.4,6.95) {$\bm{F}_k = \mathcal{R}_{k+1}\circ\mathcal{B}_k$ \ ($k \ge t_b$)};

\foreach \y in {5.0,3.0} {
    \draw[black!40, line width=0.4pt] (3.75,\y+0.4) -- (4.55,4.4);
    \draw[black!40, dash pattern=on 1.2pt off 1.0pt, line width=0.4pt] (3.75,\y-0.4) -- (4.55,1.9);
  }
  \draw[->, nomline] (1.25,5.0) -- (2.0,5.0);
  \draw[->, nomline] (2.05,5.0) -- (3.45,5.4);
  \draw[->, safeline] (2.05,5.0) -- (3.45,4.6);
  \fill[brdark] (2.05,5.0) circle (1.3pt);
  \draw[->, safeline] (1.25,3.0) -- (2.0,3.0);
  \draw[->, nomline] (2.05,3.0) -- (3.45,3.4);
  \draw[->, safeline] (2.05,3.0) -- (3.45,2.6);
  \fill[brdark] (2.05,3.0) circle (1.3pt);
\node[above] at (1.6,5.02) {$\bm{f}_k$};
  \node[anchor=south] at (2.5,5.32) {$\mathcal{W}_k^{(1)}\Pi_{11}$};
  \node[anchor=north] at (2.45,4.62) {$\mathcal{W}_k^{(1)}\Pi_{10}$};
\node[anchor=east] at (0.6,5.0) {$\bm{\mathcal{X}}_k^{(1)}$};
  \node[anchor=east] at (0.6,3.0) {$\bm{\mathcal{X}}_k^{(i)}$};
  \brnom{0.95,5.0}{0.5}
  \node at (0.95,4.0) {$\vdots$};
  \brsafe{0.95,3.0}{0.2}
  \node at (0.95,2.0) {$\vdots$};
\brnom{3.6,5.4}{0.40}
  \brsafe{3.6,4.6}{0.10}
  \node at (3.6,4.0) {$\vdots$};
  \brnom{3.6,3.4}{0.08}
  \brsafe{3.6,2.6}{0.12}
  \node at (3.6,2.0) {$\vdots$};
  \node[font=\large] at (0.7,0.5) {$N_r$ points};
  \node[font=\large] at (3.0,0.5) {$2N_r$ points};

\draw[->, nomline] (4.55,4.4) -- (4.8,4.4);
\draw[pbox] (4.8,3.25) rectangle (7.1,5.55);
  \node[anchor=north west, font=\small] at (4.82,5.53) {$j=1$};
  \draw[black!20] (4.95,4.4) -- (6.95,4.4);
  \draw[black!20] (5.95,3.4) -- (5.95,5.4);
    \fill[brdark] (5.79,4.33) circle (0.077);
    \fill[brdark] (5.86,4.29) circle (0.070);
    \fill[brdark] (5.51,4.00) circle (0.081);
    \fill[brdark] (6.47,4.89) circle (0.059);
    \fill[brdark] (6.44,4.84) circle (0.075);
    \fill[brdark] (6.13,4.58) circle (0.071);
    \fill[brdark] (5.08,3.77) circle (0.070);
    \fill[brdark] (6.17,4.64) circle (0.065);
    \fill[brdark] (5.22,3.58) circle (0.080);
    \fill[brdark] (5.54,4.00) circle (0.083);
    \fill[brdark] (6.10,4.52) circle (0.066);
    \fill[brdark] (6.24,4.57) circle (0.074);
    \fill[brdark] (6.08,4.55) circle (0.046);
    \fill[brdark] (5.53,4.25) circle (0.075);
    \fill[brdark] (6.15,4.71) circle (0.073);
    \fill[brdark] (5.69,4.09) circle (0.085);
    \fill[brdark] (5.79,4.25) circle (0.079);
    \fill[brdark] (6.25,4.68) circle (0.058);
    \fill[brdark] (5.79,4.15) circle (0.062);
    \fill[brdark] (5.62,4.27) circle (0.074);
    \fill[brdark] (5.54,4.08) circle (0.044);
    \fill[brdark] (6.25,4.47) circle (0.066);
    \fill[brdark] (5.90,4.51) circle (0.052);
    \fill[brdark] (5.95,4.30) circle (0.049);
    \fill[brdark] (6.20,4.60) circle (0.046);
    \fill[brdark] (5.18,3.85) circle (0.077);
    \fill[brdark] (6.22,4.74) circle (0.050);
    \fill[brdark] (6.64,5.02) circle (0.056);
  \draw[->, nomline] (7.1,4.4) -- node[above] {Dec.} (7.8,4.4);
\draw[pbox] (7.8,3.25) rectangle (10.1,5.55);
  \draw[black!20] (7.95,4.4) -- (9.95,4.4);
  \draw[black!20] (8.95,3.4) -- (8.95,5.4);
    \fill[brdark] (8.85,4.60) circle (0.077);
    \fill[brdark] (8.86,4.27) circle (0.070);
    \fill[brdark] (8.58,4.31) circle (0.081);
    \fill[brdark] (9.39,4.57) circle (0.059);
    \fill[brdark] (9.36,4.50) circle (0.075);
    \fill[brdark] (9.11,4.47) circle (0.071);
    \fill[brdark] (8.28,4.74) circle (0.070);
    \fill[brdark] (9.15,4.60) circle (0.065);
    \fill[brdark] (8.27,3.70) circle (0.080);
    \fill[brdark] (8.59,4.21) circle (0.083);
    \fill[brdark] (9.07,4.38) circle (0.066);
    \fill[brdark] (9.16,4.14) circle (0.074);
    \fill[brdark] (9.07,4.56) circle (0.046);
    \fill[brdark] (8.69,5.09) circle (0.075);
    \fill[brdark] (9.17,4.88) circle (0.073);
    \fill[brdark] (8.70,4.10) circle (0.085);
    \fill[brdark] (8.81,4.36) circle (0.079);
    \fill[brdark] (9.20,4.50) circle (0.058);
    \fill[brdark] (8.77,4.02) circle (0.062);
    \fill[brdark] (8.74,4.89) circle (0.074);
    \fill[brdark] (8.63,4.50) circle (0.044);
    \fill[brdark] (9.12,3.80) circle (0.066);
    \fill[brdark] (8.97,4.92) circle (0.052);
    \fill[brdark] (8.91,4.07) circle (0.049);
    \fill[brdark] (9.15,4.38) circle (0.046);
    \fill[brdark] (8.36,4.73) circle (0.077);
    \fill[brdark] (9.22,4.78) circle (0.050);
    \fill[brdark] (9.53,4.54) circle (0.056);
  \draw[->, nomline] (10.1,4.4) -- node[above] {aPC} (10.8,4.4);
\draw[pbox] (10.8,3.25) rectangle (13.1,5.55);
  \draw[black!20] (10.95,4.4) -- (12.95,4.4);
  \draw[black!20] (11.95,3.4) -- (11.95,5.4);
    \fill[brdark, shift={(11.33,3.78)}] (0,0.132) -- (0.132,0) -- (0,-0.132) -- (-0.132,0) -- cycle;
    \fill[brdark, shift={(11.33,4.45)}] (0,0.195) -- (0.195,0) -- (0,-0.195) -- (-0.195,0) -- cycle;
    \fill[brdark, shift={(11.33,5.10)}] (0,0.118) -- (0.118,0) -- (0,-0.118) -- (-0.118,0) -- cycle;
    \fill[brdark, shift={(12.00,3.78)}] (0,0.195) -- (0.195,0) -- (0,-0.195) -- (-0.195,0) -- cycle;
    \fill[brdark, shift={(12.00,4.45)}] (0,0.290) -- (0.290,0) -- (0,-0.290) -- (-0.290,0) -- cycle;
    \fill[brdark, shift={(12.00,5.10)}] (0,0.175) -- (0.175,0) -- (0,-0.175) -- (-0.175,0) -- cycle;
    \fill[brdark, shift={(12.65,3.78)}] (0,0.118) -- (0.118,0) -- (0,-0.118) -- (-0.118,0) -- cycle;
    \fill[brdark, shift={(12.65,4.45)}] (0,0.175) -- (0.175,0) -- (0,-0.175) -- (-0.175,0) -- cycle;
    \fill[brdark, shift={(12.65,5.10)}] (0,0.105) -- (0.105,0) -- (0,-0.105) -- (-0.105,0) -- cycle;
  \draw[nomline] (13.1,4.4) -- node[above] {Cor.} (13.75,4.4);
\draw[->, safeline] (4.55,1.9) -- (4.8,1.9);
  \node[sbox, anchor=west] (same) at (4.8,1.9) {Same as above \ ($j=0$)};
  \draw[safeline] (same.east) -- (13.75,1.9);

\draw[->, nomline] (13.75,4.4) -- (14.3,4.95);
  \draw[->, nomline] (13.75,4.4) -- (14.3,4.2);
  \draw[->, safeline] (13.75,1.9) -- (14.3,2.5);
  \draw[->, safeline] (13.75,1.9) -- (14.3,1.8);
  \brdnom{14.55,5.0}{0.4395}
  \brdnom{14.55,4.2}{0.2805}
  \node at (14.55,3.45) {$\vdots$};
  \brdsafe{14.55,2.55}{0.1564}
  \brdsafe{14.55,1.85}{0.1236}
  \node at (14.55,1.2) {$\vdots$};
  \node[font=\large] at (14.55,0.5) {$N_r$ points};

\coordinate (brC) at (current bounding box.center);
  \node[font=\normalsize] at (brC |- 0,-0.55) {\tikz[baseline=-0.6ex]\fill[black!75] (0,0) circle (0.13);~nominal ($j=1$)\quad
    \tikz[baseline=-0.6ex]\draw[black!75, line width=1.2pt, fill=white] (0,0) circle (0.13);~safe ($j=0$)\quad
    \tikz[baseline=-0.6ex]\draw[black!75, line width=0.6pt]
      (0,0.163) -- (0.163,0) -- (0,-0.163) -- (-0.163,0) -- cycle;~resampled points\quad
    \tikz[baseline=-0.6ex]\draw[->, >=stealth, black!75, line width=0.7pt] (0,0) -- (0.6,0);~nominal\quad
    \tikz[baseline=-0.6ex]\draw[->, >=stealth, black!75, dash pattern=on 1.6pt off 1.2pt, line width=0.7pt] (0,0) -- (0.6,0);~safe\quad
    marker area $\propto$ weight};
\end{tikzpicture}
 \caption{Scenario propagation from stage $k$ to $k+1$: branching by the transition probability matrix followed by mode-wise moment-based aPC resampling.}
    \label{fig:branch_resample}
\end{figure}
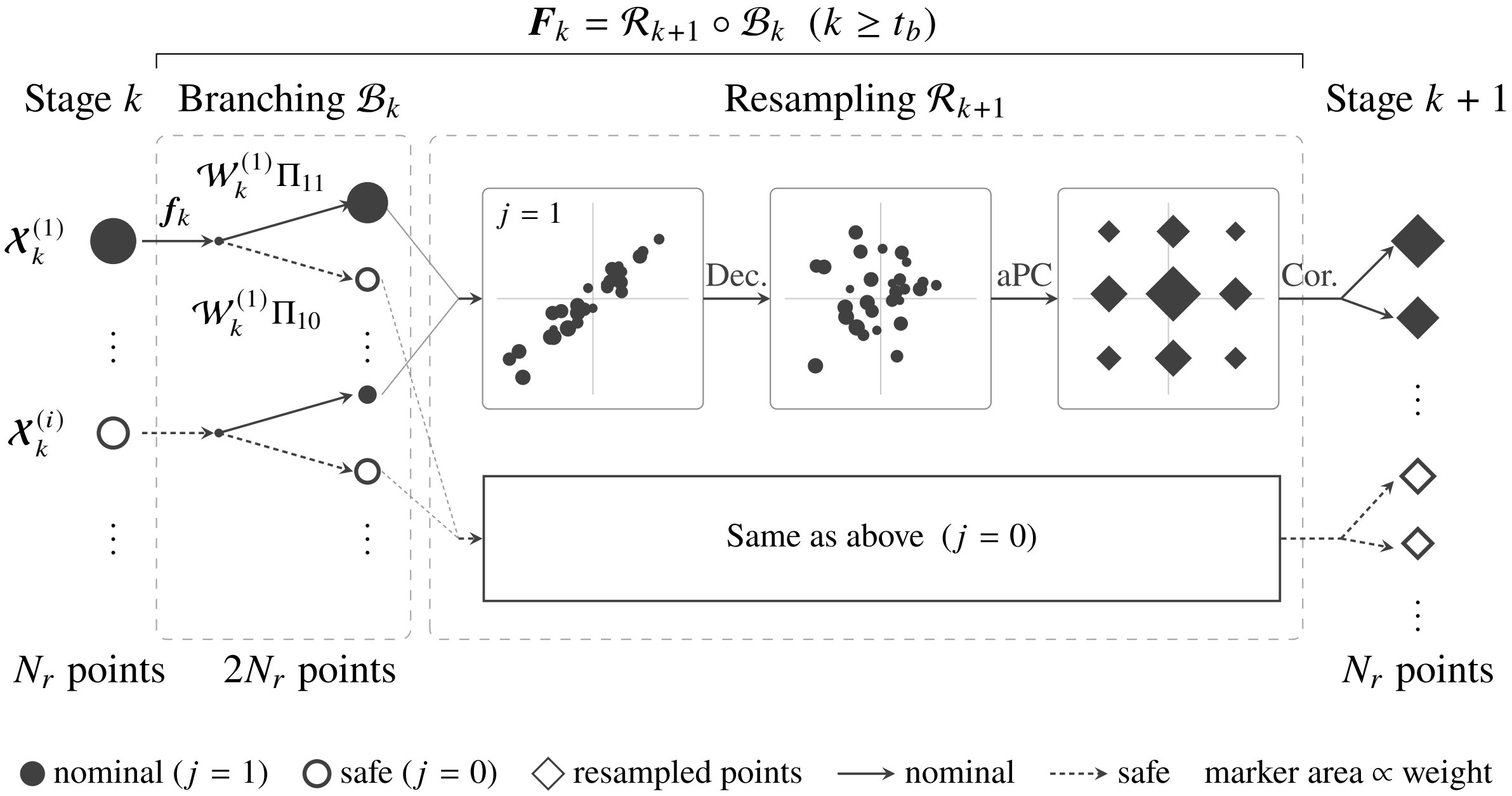

Figure~\ref{fig:branch_resample} shows a schematic of the dynamics for $k \ge t_b$.
The branching operator $\mathcal{B}_{k}$ duplicates each representative point into each subsequent mode.
It multiplies the weight by the transition probabilities $\Pi_{s0}$ and $\Pi_{s1}$ from the current mode $s$ to safe mode and to nominal mode, respectively.
The number of post-branching points $N_{\mathrm{br}} = 2N_r$ is twice the number of input points.
The resampling operator $\mathcal{R}_{k+1}$ partitions the post-branching points by mode, compresses each mode-wise set by Eq.~\eqref{eq:apc_resampling}, and stacks the compressed sets into the set at stage $k+1$.
The selection matrix $\mathcal{E}_{k+1}^{j}$ extracts the points of mode $j$ from the post-branching points, and $P_{k+1}^{j}$ is the probability of mode $j$.
The map $\mathcal{Q}_{k+1}^{j}$ computes the one-dimensional quadrature rules and takes their tensor product.

\subsubsection{Branching Operator}
The branching operator $\mathcal{B}_{k}$ propagates each representative point $\bm{\mathcal{X}}_{k}^{(i)}$ to stage $k+1$
with the deterministic dynamics function $\bm{f}_k$ and the control input $\bm{\mathcal{U}}_{k}^{(i)} = \mathcal{S}_{k}^{(i)} \bm{\mathcal{V}}_{k}^{(i)}$,
so the points in safe mode propagate without thrust.
It then duplicates the propagated point into each subsequent mode $j \in \{0, 1\}$ and multiplies the probability weight by the transition probability:
\begin{equation}
    \mathcal{B}_{k}
    \left(
        \boldsymbol{X}_{k},
        \boldsymbol{V}_{k},
        \boldsymbol{W}_{k},
        \boldsymbol{S}_{k}
    \right)
    :=
    \left\{
        \left(
            \bm{\mathcal{X}}_{k+1}^{\mathrm{br},(i,j)},\,
            \mathcal{W}_{k+1}^{\mathrm{br},(i,j)},\,
            j
        \right)
    \right\}_{i = 1, \dots, N_r,\; j \in \{0, 1\}}
    =
    \left(
        \boldsymbol{X}_{k+1}^{\mathrm{br}},
        \boldsymbol{W}_{k+1}^{\mathrm{br}},
        \boldsymbol{S}_{k+1}^{\mathrm{br}}
    \right)
    \label{eq:branching_operator}
\end{equation}
where the third element $j$ is the mode of the post-branching point.
The post-branching state matrix
$\boldsymbol{X}_{k+1}^{\mathrm{br}} = [\boldsymbol{X}_{k+1}^{\mathrm{br},0} \; \boldsymbol{X}_{k+1}^{\mathrm{br},1}] \in \mathbb{R}^{n_x \times N_{\mathrm{br}}}$,
weight vector
$\boldsymbol{W}_{k+1}^{\mathrm{br}} = [(\boldsymbol{W}_{k+1}^{\mathrm{br},0})^{\top} \; (\boldsymbol{W}_{k+1}^{\mathrm{br},1})^{\top}]^{\top} \in \mathbb{R}^{N_{\mathrm{br}}}$,
and mode vector
$\boldsymbol{S}_{k+1}^{\mathrm{br}} = [\boldsymbol{0}^{\top} \; \boldsymbol{1}^{\top}]^{\top} \in \{0, 1\}^{N_{\mathrm{br}}}$
arrange the points by mode, where $\boldsymbol{0}$ and $\boldsymbol{1}$ are vectors of length $N_r$.
The $i$th column of $\boldsymbol{X}_{k+1}^{\mathrm{br},j}$ and the $i$th element of $\boldsymbol{W}_{k+1}^{\mathrm{br},j}$ are the post-branching point and weight
\begin{align}
    \bm{\mathcal{X}}_{k+1}^{\mathrm{br},(i,j)}
    & =
    \bm{f}_{k}
    \left(
        \bm{\mathcal{X}}_{k}^{(i)},
        \mathcal{S}_{k}^{(i)} \bm{\mathcal{V}}_{k}^{(i)}
    \right)
    \\
    \mathcal{W}_{k+1}^{\mathrm{br},(i,j)}
    & =
    \mathcal{W}_{k}^{(i)}
    \Pi_{\mathcal{S}_{k}^{(i)} j}
\end{align}

\subsubsection{Resampling Operator}
The resampling operator $\mathcal{R}_{k+1}$ compresses the post-branching set mode by mode
and returns the representative-point set at stage $k+1$:
\begin{equation}
    \mathcal{R}_{k+1}
    \left(
        \boldsymbol{X}_{k+1}^{\mathrm{br}},
        \boldsymbol{W}_{k+1}^{\mathrm{br}},
        \boldsymbol{S}_{k+1}^{\mathrm{br}}
    \right)
    :=
    \left(
        \boldsymbol{X}_{k+1},
        \boldsymbol{W}_{k+1},
        \boldsymbol{S}_{k+1}
    \right)
    \label{eq:resampling_operator}
\end{equation}
where Eq.~\eqref{eq:resampling_stack} at the end of this section gives the output.
Let us introduce, for convenience, the total probability $P_{k+1}^{j} = \boldsymbol{1}^{\top} \boldsymbol{W}_{k+1}^{\mathrm{br},j}$ of mode $j$
and the normalized weights $\widehat{\boldsymbol{W}}_{k+1}^{\mathrm{br},j} = \boldsymbol{W}_{k+1}^{\mathrm{br},j} / P_{k+1}^{j} \in \mathbb{R}^{N_{\mathrm{br}}^{j}}$,
where $N_{\mathrm{br}}^{j} = N_r$ is the number of post-branching points in mode $j$,
so that each mode-wise set can be resampled as an independent weighted sample set.

The set $\boldsymbol{X}_{k+1}^{\mathrm{br},j}$ and the weights $\widehat{\boldsymbol{W}}_{k+1}^{\mathrm{br},j}$ of mode $j$ correspond to the weighted sample set $\{\bm{x}^{(i)}\}_{i=1}^{N_s}$ and the normalized weights $\{\hat{\omega}_{i}\}_{i=1}^{N_s}$ of Section~\ref{subsec:whitening_apc} with $N_s = N_{\mathrm{br}}^{j}$.
The post-branching points are correlated across the state dimensions, so the resampling operator decorrelates them as in Section~\ref{subsec:whitening_apc} before applying the quadrature rule.
Equation~\eqref{eq:apc_mean_cov}, written in matrix form, gives the weighted mean, the centered state matrix, and the weighted covariance matrix as
\begin{align}
    \overline{\boldsymbol{X}}_{k+1}^{\mathrm{br},j}
    & =
    \boldsymbol{X}_{k+1}^{\mathrm{br},j}
    \widehat{\boldsymbol{W}}_{k+1}^{\mathrm{br},j}
    \label{eq:modewise_mean_covariance}
    \\
    \Delta\boldsymbol{X}_{k+1}^{\mathrm{br},j}
    & =
    \boldsymbol{X}_{k+1}^{\mathrm{br},j}
    -
    \overline{\boldsymbol{X}}_{k+1}^{\mathrm{br},j}
    \boldsymbol{1}^{\top}
    \\
    \boldsymbol{\Sigma}_{k+1}^{\mathrm{br},j}
    & =
    \Delta\boldsymbol{X}_{k+1}^{\mathrm{br},j}
    \operatorname{diag}
    \left(
        \widehat{\boldsymbol{W}}_{k+1}^{\mathrm{br},j}
    \right)
    \left(
        \Delta\boldsymbol{X}_{k+1}^{\mathrm{br},j}
    \right)^{\top}
\end{align}
where $\overline{\boldsymbol{X}}_{k+1}^{\mathrm{br},j} \in \mathbb{R}^{n_x}$ is the weighted mean vector,
$\Delta\boldsymbol{X}_{k+1}^{\mathrm{br},j} \in \mathbb{R}^{n_x \times N_{\mathrm{br}}^{j}}$ is the matrix obtained by subtracting the mean from each column,
$\operatorname{diag}(\cdot)$ is the $N_{\mathrm{br}}^{j} \times N_{\mathrm{br}}^{j}$ diagonal matrix whose diagonal elements are the elements of the vector,
and $\boldsymbol{\Sigma}_{k+1}^{\mathrm{br},j} \in \mathbb{R}^{n_x \times n_x}$ is the symmetric positive semidefinite covariance matrix.
The regularized covariance matrix has the eigendecomposition
\begin{equation}
    \boldsymbol{\Sigma}_{k+1}^{\mathrm{br},j}
    + \epsilon_{\Sigma}\boldsymbol{I}
    =
    \boldsymbol{Q}_{k+1}^{j}
    \boldsymbol{\Lambda}_{k+1}^{j}
    \left(\boldsymbol{Q}_{k+1}^{j}\right)^{\top}
    \label{eq:modewise_eigendecomposition}
\end{equation}
where $\boldsymbol{I}$ is the identity matrix of order $n_x$,
$\boldsymbol{Q}_{k+1}^{j} \in \mathbb{R}^{n_x \times n_x}$ is the orthogonal matrix whose columns are the eigenvectors,
$\boldsymbol{\Lambda}_{k+1}^{j} \in \mathbb{R}^{n_x \times n_x}$ is the positive diagonal matrix whose diagonal elements are the eigenvalues,
and $\epsilon_{\Sigma}$ is the same regularization constant as in Section~\ref{subsec:whitening_apc}.
Equation~\eqref{eq:apc_whitening}, applied to all columns at once, transforms the post-branching states into the decorrelated coordinates:
\begin{equation}
    \widetilde{\boldsymbol{X}}_{k+1}^{\mathrm{br},j}
    =
    \left(\boldsymbol{\Lambda}_{k+1}^{j}\right)^{-1/2}
    \left(\boldsymbol{Q}_{k+1}^{j}\right)^{\top}
    \Delta\boldsymbol{X}_{k+1}^{\mathrm{br},j}
    \label{eq:modewise_whitening}
\end{equation}
The $i$th column of $\widetilde{\boldsymbol{X}}_{k+1}^{\mathrm{br},j} \in \mathbb{R}^{n_x \times N_{\mathrm{br}}^{j}}$ holds the decorrelated coordinates of the point $\bm{\mathcal{X}}_{k+1}^{\mathrm{br},(i,j)}$ and corresponds to $\bm{z}^{(i)}$ of Eq.~\eqref{eq:apc_whitening}.
The resampling operator computes an $n$-point one-dimensional aPC quadrature rule along each row of $\widetilde{\boldsymbol{X}}_{k+1}^{\mathrm{br},j}$ (each decorrelated coordinate axis) under the weights $\widehat{\boldsymbol{W}}_{k+1}^{\mathrm{br},j}$, as in Section~\ref{subsec:multidim_apc}.
The tensor product of Eq.~\eqref{eq:apc_tensor_product} gives the resampled points and weights as
\begin{equation}
    \left(
        \widetilde{\boldsymbol{X}}_{k+1}^{j},
        \widehat{\boldsymbol{W}}_{k+1}^{j}
    \right)
    =
    \mathcal{Q}_{k+1}^{j}
    \left(
        \widetilde{\boldsymbol{X}}_{k+1}^{\mathrm{br},j},
        \widehat{\boldsymbol{W}}_{k+1}^{\mathrm{br},j}
    \right)
    \label{eq:apc_resampling}
\end{equation}
where $\mathcal{Q}_{k+1}^{j}$ computes the one-dimensional quadrature rules and takes their tensor product as in Section~\ref{subsec:multidim_apc}.
The inputs $\widetilde{\boldsymbol{X}}_{k+1}^{\mathrm{br},j}$ and $\widehat{\boldsymbol{W}}_{k+1}^{\mathrm{br},j}$ correspond to the sample set $\{\bm{z}^{(i)}\}_{i=1}^{N_s}$ and the weights $\{\hat{\omega}_{i}\}_{i=1}^{N_s}$ of that section.
Each column of the output $\widetilde{\boldsymbol{X}}_{k+1}^{j} \in \mathbb{R}^{n_x \times n^{n_x}}$ is a point $\bm{\zeta}^{(\bm{h})}$ of Eq.~\eqref{eq:apc_tensor_product},
and each element of $\widehat{\boldsymbol{W}}_{k+1}^{j} \in \mathbb{R}^{n^{n_x}}$ is its weight $w^{(\bm{h})}$.
Equation~\eqref{eq:apc_inverse_transform} maps the resampled points back to the original coordinates, and the mode probability $P_{k+1}^{j}$ scales the weights:
\begin{equation}
    \begin{aligned}
        \boldsymbol{X}_{k+1}^{j}
        & =
        \overline{\boldsymbol{X}}_{k+1}^{\mathrm{br},j}
        \boldsymbol{1}^{\top}
        +
        \boldsymbol{Q}_{k+1}^{j}
        \left(\boldsymbol{\Lambda}_{k+1}^{j}\right)^{1/2}
        \widetilde{\boldsymbol{X}}_{k+1}^{j}
        \\
        \boldsymbol{W}_{k+1}^{j}
        & =
        P_{k+1}^{j}\,
        \widehat{\boldsymbol{W}}_{k+1}^{j}
    \end{aligned}
    \label{eq:modewise_inverse_transform}
\end{equation}
where $\boldsymbol{1} \in \mathbb{R}^{n^{n_x}}$,
and $\boldsymbol{X}_{k+1}^{j} \in \mathbb{R}^{n_x \times n^{n_x}}$ and $\boldsymbol{W}_{k+1}^{j} \in \mathbb{R}^{n^{n_x}}$ are the resampled states and weights of mode $j$.
The resampling operator stacks the mode-wise representative-point sets into a single set:
\begin{equation}
    \begin{aligned}
        \boldsymbol{X}_{k+1}
        & =
        \begin{bmatrix}
            \boldsymbol{X}_{k+1}^{0}
            &
            \boldsymbol{X}_{k+1}^{1}
        \end{bmatrix}
        \\
        \boldsymbol{W}_{k+1}
        & =
        \begin{bmatrix}
            \boldsymbol{W}_{k+1}^{0}
            &
            \boldsymbol{W}_{k+1}^{1}
        \end{bmatrix}^{T}
        \\
        \boldsymbol{S}_{k+1}
        & =
        \begin{bmatrix}
            \boldsymbol{0}
            &
            \boldsymbol{1}
        \end{bmatrix}^{T}
    \end{aligned}
    \label{eq:resampling_stack}
\end{equation}
where $\boldsymbol{0}$ and $\boldsymbol{1}$ are vectors of length $n^{n_x}$.
The resampled set contains $N_r = 2n^{n_x}$ points.
The first $n^{n_x}$ points belong to safe mode, and the last $n^{n_x}$ points belong to nominal mode.
 
\subsection{Conversion of the Control Constraint}
\label{sec:deterministic_constraint}
The proposed method optimizes the commanded control $\bm{\mathcal{V}}_{k}^{(i)} \in \mathbb{R}^{n_u}$ of each representative point directly as a decision variable.
The control input $\bm{\mathcal{U}}_{k}^{(i)} = \mathcal{S}_{k}^{(i)} \bm{\mathcal{V}}_{k}^{(i)}$ of a point in safe mode ($\mathcal{S}_{k}^{(i)} = 0$) is $\boldsymbol{0}$ regardless of the command.

The constraint imposes the same thrust upper bound on all points.
The constraint function of representative point $i$ is
\begin{equation}
\begin{aligned}
    c_k^{(i)}
    \left(
        \bm{\mathcal{U}}_{k}^{(i)}
    \right)
    &\coloneq
    \left\|
        \bm{\mathcal{U}}_{k}^{(i)}
    \right\|^{2}
    - u_{\mathrm{UB}}^{2}
    \\
    &=
    \left(\mathcal{S}_{k}^{(i)}\right)^{2}
    \left\|
        \bm{\mathcal{V}}_{k}^{(i)}
    \right\|^{2}
    - u_{\mathrm{UB}}^{2}
\end{aligned}
    \label{eq:representative_thrust_constraint_function}
\end{equation}
The thrust constraint is
\begin{equation}
    c_k^{(i)}
    \left(
        \bm{\mathcal{U}}_{k}^{(i)}
    \right)
    \le 0
    \qquad
    \forall i = 1, \dots, N_r
    \label{eq:representative_thrust_constraint}
\end{equation}
The constraint function uses the squared norm instead of the norm because $\|\bm{\mathcal{U}}_{k}^{(i)}\|$ is not differentiable at $\bm{\mathcal{U}}_{k}^{(i)} = \boldsymbol{0}$, whereas its square is smooth.
Stacking Eq.~\eqref{eq:representative_thrust_constraint_function} over all representative points gives the deterministic stage constraint
\begin{equation}
    C_k\left(\boldsymbol{U}_k\right)
    \coloneq
    \left[
        c_k^{(1)}
        \;
        c_k^{(2)}
        \;
        \cdots
        \;
        c_k^{(N_r)}
    \right]^{\top}
    \le \boldsymbol{0}
    \label{eq:deterministic_stage_constraint}
\end{equation}
This constraint guarantees the thrust bound only at the representative points, not at the other states of the distribution. \subsection{Deterministic Optimal Control Problem}
\label{sec:deterministic_ocp}
The representative-point sets reduce the stochastic optimal control problem to the following deterministic optimal control problem in the commanded controls $\mathbb{V}$:
\begin{align}
    \min_{\mathbb{V}} \quad
    & J_D(\boldsymbol{X}_0, \mathbb{V})
    \label{eq:deterministic_ocp} \\
    \text{subject to} \quad
    & \left(
        \boldsymbol{X}_{k+1},
        \boldsymbol{W}_{k+1},
        \boldsymbol{S}_{k+1}
    \right)
    \nonumber \\
    & \quad =
    \boldsymbol{F}_{k}
    \left(
        \boldsymbol{X}_{k},
        \boldsymbol{V}_{k},
        \boldsymbol{W}_{k},
        \boldsymbol{S}_{k}
    \right)
    && k \in \mathbb{N}_{N-1} \nonumber \\
    & \boldsymbol{U}_k = \boldsymbol{V}_k \odot \boldsymbol{S}_k
    && k \in \mathbb{N}_{N-1} \nonumber \\
    & C_k(\boldsymbol{U}_k) \le \boldsymbol{0}
    && k \in \mathbb{N}_{N-1} \nonumber \\
    & \boldsymbol{X}_0 = \bar{\boldsymbol{X}}_0
    \nonumber
\end{align}
where Eqs.~\eqref{eq:deterministic_objective}, \eqref{eq:deterministic_propagation}, and \eqref{eq:deterministic_stage_constraint} define $J_D$, $\boldsymbol{F}_k$, and $C_k$, respectively,
and $\odot$ is the Hadamard (element-wise) product.
The initial representative-point set $\bar{\boldsymbol{X}}_0$ consists of the initial state $\bm{x}_0$ in nominal mode with weight one when $P_{\mathrm{S},0} = 0$.
The set consists of two copies of $\bm{x}_0$, one in nominal mode with weight $1 - P_{\mathrm{S},0}$ and one in safe mode with weight $P_{\mathrm{S},0}$, when $P_{\mathrm{S},0} > 0$.

\subsection{Solution by Differential Dynamic Programming}
\label{sec:proposed_solver}
Equation~\eqref{eq:deterministic_ocp} is a discrete-time deterministic optimal control problem whose decision variables are the stage-wise commands $\boldsymbol{V}_k$, so Differential Dynamic Programming (DDP)~\cite{Jacobson1970} solves it.
DDP updates the control law stage by stage with the nonlinear propagation map $\boldsymbol{F}_k$ itself, so its computational cost grows linearly with the number of stages.
The solver of this study limits the update of each iteration by a trust region, as the hybrid DDP of Lantoine and Russell~\cite{Lantoine2012} does.
The solver reduces to the iterative linear quadratic regulator (iLQR)~\cite{Todorov2005} when the backward pass omits the second derivatives of $\boldsymbol{F}_k$.
The double-integrator problem of Section~\ref{sec:dip_result} retains the second derivatives and uses the full DDP, which improves convergence and reduces the number of iterations.
The planar Earth--Mars transfer problem of Section~\ref{sec:tbp_result} omits them and uses iLQR to reduce the computational cost, although the second-order solution is possible in principle.
Appendices~\ref{sec:policy_affine} and \ref{sec:policy_reopt} give the control policies that determine the command for a realized state from the commands optimized at the representative points.
 \section{Double-Integrator Problem}
\label{sec:dip_result}
This section first applies the proposed method to the one-dimensional double-integrator problem of Ozaki et al.\cite{Ozaki2022}.
The results show that the control is robust against MTEs and optimal with respect to the expected objective function.
The linear dynamics of this problem isolate the effects of branching, resampling, and the thrust constraint from the effects of nonlinear dynamics.

\subsection{Problem Setting}
\label{sec:dip_setup}
The state $\boldsymbol{x}_{k} = [r_{k},\ \dot{r}_{k}]^{\top}$ consists of the position and the velocity and obeys
\begin{equation}
    \begin{aligned}
        \boldsymbol{x}_{k+1}
        & =
                \begin{bmatrix}
            1 & \Delta t \\
            0 & 1
        \end{bmatrix}
        \boldsymbol{x}_{k} +         \begin{bmatrix}
            0 \\
            b
        \end{bmatrix}s_{k}v_{k}, \\
    \end{aligned}
    \label{eq:dyn_double_integrator}
\end{equation}
where $v_{k}$ is the commanded control and $s_{k} \in \{0,1\}$ is the mode.
All quantities in this example are nondimensional.
The spacecraft starts at rest from the initial state $\bar{\boldsymbol{x}}_{0}$ and must reach the origin $\boldsymbol{x}_{f}$ in $N$ stages.
The thrust bound $|u_{k}| \le u_{\mathrm{UB}}$ applies to all representative points as in Section~\ref{sec:deterministic_constraint}.

The objective function is
\begin{align}
    J(\boldsymbol{x}_{0}, \pi)
    & =
    \sum_{k=0}^{N-1}\mathbb{E}\!\left[\, l_{k}(u_{k}) \,\right]
    + \mathbb{E}\!\left[\, \varphi(\boldsymbol{x}_{N}) \,\right],
    \label{eq:objective_double_integrator} \\[0.5em]
    l_{k}(u_{k})
    & =
    c_u\sqrt{u_{k}^{2}+ \varepsilon},
    \label{eq:stage_cost_smooth} \\[0.5em]
    \varphi(\boldsymbol{x}_{N})
    & =
    \left(\boldsymbol{x}_{N}- \boldsymbol{x}_{f}\right)^{\top}
    \boldsymbol{Q}_{f}
    \left(\boldsymbol{x}_{N}- \boldsymbol{x}_{f}\right)
    \label{eq:terminal_cost}
\end{align}
where $\boldsymbol{Q}_{f} = c_f \boldsymbol{I}_{2}$.
The smoothing parameter $\varepsilon$ makes the stage cost differentiable at $u_{k}=0$.

The Markov jump model of Section~\ref{sec:stochastic_safe_mode} represents the safe-mode process with a stage length of about 7 days.
Equation~\eqref{eq:markov_transition} gives the per-stage transition probabilities $P_{\mathrm{NS}} = 0.02791$ and $P_{\mathrm{SS}} = 0.04929$.
The spacecraft starts in nominal mode ($P_{\mathrm{S},0} = 0$).
The proposed method applies only branching during the first $t_b = 5$ stages, which increases the number of representative points to 32 at $k = 5$.
Table~\ref{tab:dip_parameter_settings} summarizes the parameter settings.

\begin{table}[tb]
    \centering
    \caption{Parameter settings of the double-integrator problem.} \label{tab:dip_parameter_settings}
    \begin{tabular}{lll}
        \hline
        Parameter                                   & Symbol                     & Value                     \\
        \hline
        Number of stages                            & $N$                    & 39                            \\
        Time step                                   & $\Delta t$                 & 0.15                      \\
        Control sensitivity                         & $b$                        & 0.25                      \\
        Initial state                               & $\bar{\boldsymbol{x}}_{0}$ & $[-10,\ 0]^{\top}$        \\
        Target state                                & $\boldsymbol{x}_{f}$       & $[0,\ 0]^{\top}$          \\
        Thrust bound                                & $u_{\mathrm{UB}}$          & 1                         \\
        Control weight                              & $c_{u}$                    & $1.0$                     \\
        Terminal weight                             & $c_{f}$                    & $10^{4}$                  \\
        Smoothing parameter                         & $\varepsilon$              & $10^{-10}$                \\
        Transition probability (nominal $\to$ safe) & $P_{\mathrm{NS}}$                   & 0.02791          \\
        Transition probability (safe $\to$ safe)    & $P_{\mathrm{SS}}$                   & 0.04929          \\
        First resampling stage                      & $t_b + 1$                  & 6                         \\
        Level of the quadrature rule                & $l$                        & 2                         \\
\hline
    \end{tabular}
\end{table}

\subsection{Nominal Trajectory and Control}
\label{sec:dip_nominal}
\begin{figure}[H]
    \centering
    \begin{minipage}[t]{0.49\textwidth}
        \centering
        \includegraphics[width=\linewidth]{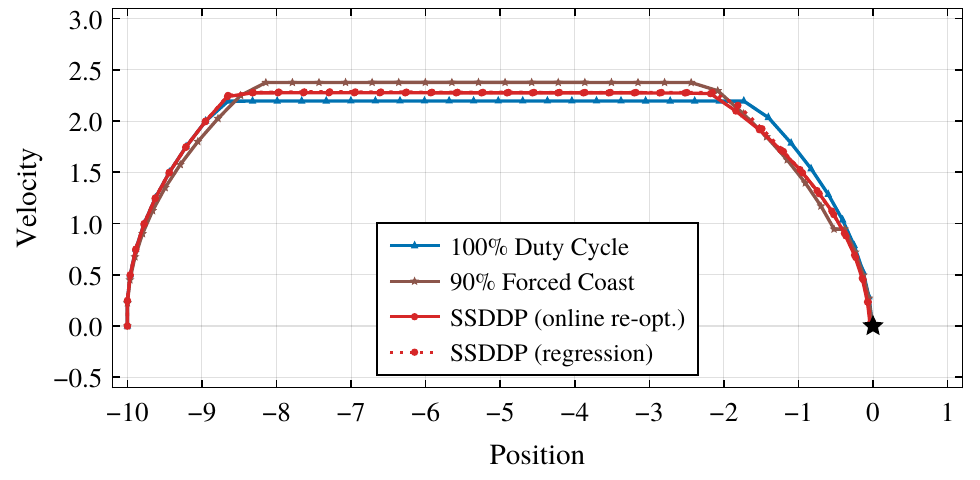}
        \par
        {\footnotesize (a) Nominal trajectories in the state space}
    \end{minipage}
    \hfill
    \begin{minipage}[t]{0.49\textwidth}
        \centering
        \includegraphics[width=\linewidth]{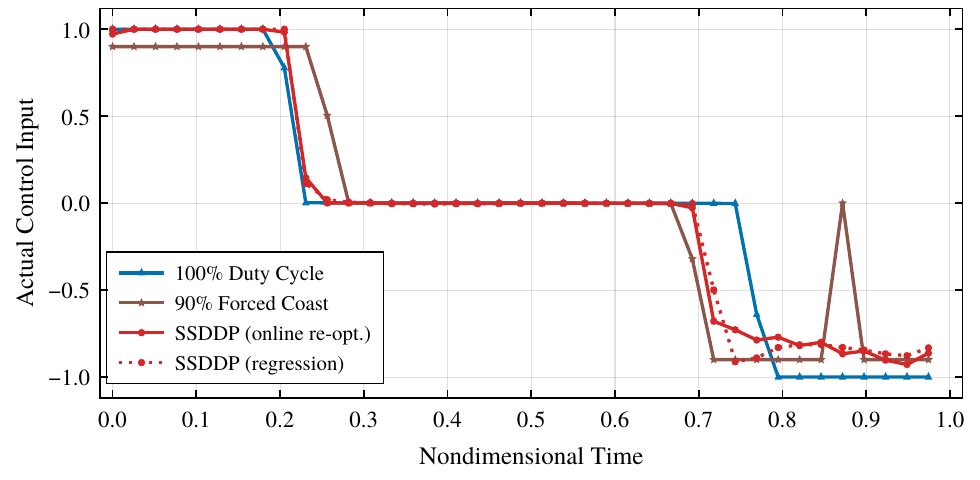}
        \par
        {\footnotesize (b) Nominal control inputs}
    \end{minipage}
    \caption{Nominal (a) trajectories and (b) control inputs of the double-integrator problem for the proposed method, the duty cycle, and the forced coast.}
    \label{fig:dip_nominal}
\end{figure}

Figure~\ref{fig:dip_nominal} compares the nominal trajectories and control inputs of the proposed method and two conventional methods, the duty cycle and the forced coast with a duty cycle.
The nominal trajectories contain no safe-mode events.
The 100\% duty cycle permits thrust over the entire interval and gives the fuel-minimum solution at the expense of robustness.
The forced coast with a 90\% duty cycle imposes a one-stage coast arc starting at stage $t = 34$.
It also reduces the upper bound of the control input to $u_{\mathrm{UB}}$ with the predetermined duty-cycle ratio $r = 0.90$.
This method is more robust but less fuel-efficient.
A grid search determines the coast-arc parameters and the duty-cycle ratio that minimize the objective function $J$ of Eq.~\eqref{eq:objective_double_integrator} with the weights in Table~\ref{tab:dip_parameter_settings}.

The conventional methods yield bang-bang control that thrusts at the upper bound in the acceleration arc and coasts in the deceleration arc.
The proposed method also yields bang-bang control in the acceleration and coast arcs: it thrusts at the upper bound from the nondimensional time 0.00 to 0.23 and coasts from 0.26 to 0.72.
It further keeps the thrust magnitude between 0.81 and 0.91 in the deceleration arc from 0.74 to 1.00 to improve robustness, as the duty cycle does.
These results imply that the proposed method automatically generates margins similar to those of the duty cycle and the forced coast.

\subsection{Monte Carlo Simulation}
\label{sec:dip_mc}
\begin{figure}[H]
    \centering
    \begin{minipage}[t]{0.49\textwidth}
        \centering
        \includegraphics[width=\linewidth]{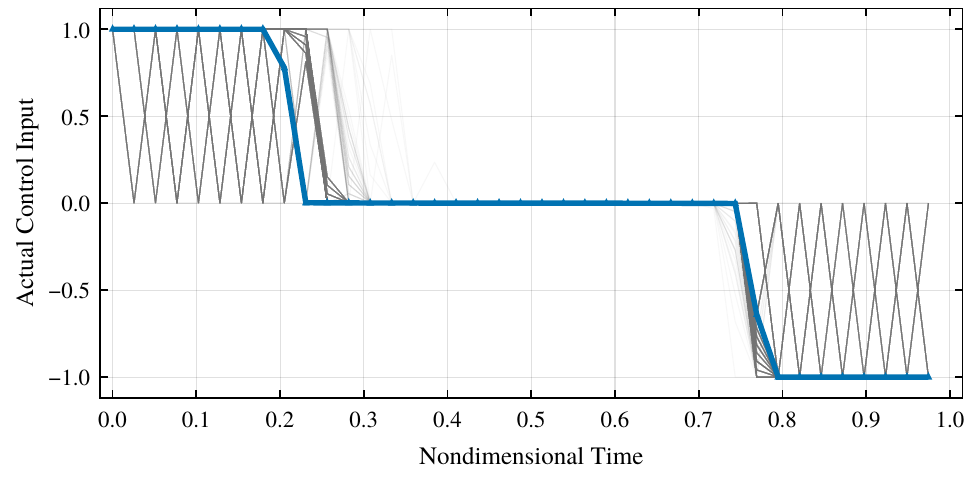}
        \par
        {\footnotesize (a) Duty cycle $r = 1.00$}
    \end{minipage}
    \hfill
    \begin{minipage}[t]{0.49\textwidth}
        \centering
        \includegraphics[width=\linewidth]{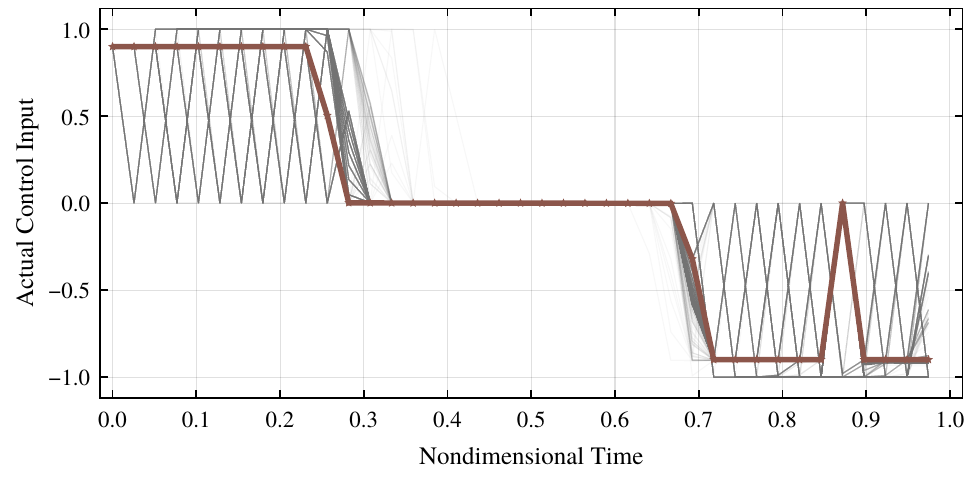}
        \par
        {\footnotesize (b) Forced coast $(34, 1, 0.90)$}
    \end{minipage}
    \par\vspace{0.5em}
    \begin{minipage}[t]{0.49\textwidth}
        \centering
        \includegraphics[width=\linewidth]{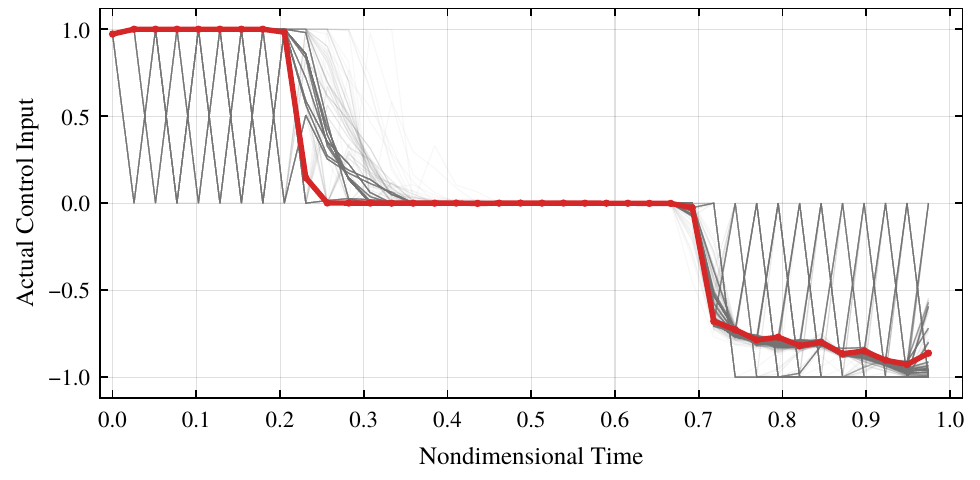}
        \par
        {\footnotesize (c) Proposed method (online re-optimization)}
    \end{minipage}
    \hfill
    \begin{minipage}[t]{0.49\textwidth}
        \centering
        \includegraphics[width=\linewidth]{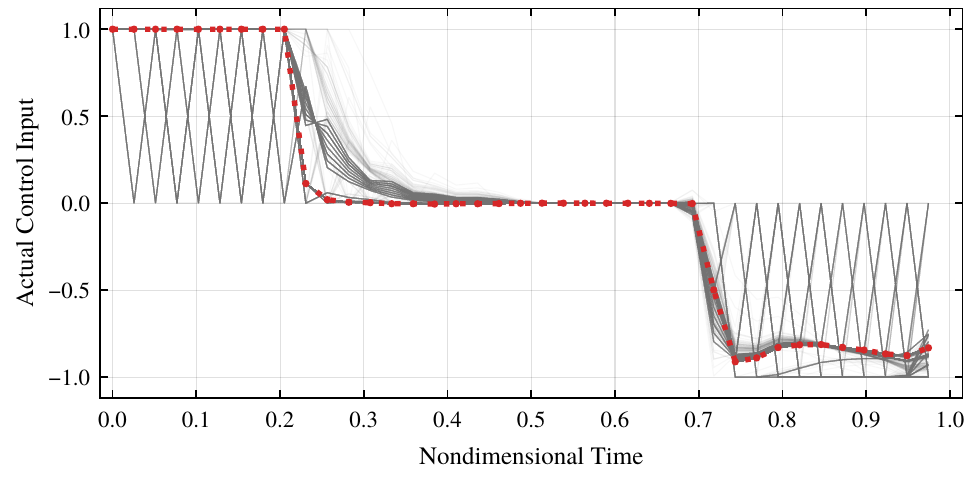}
        \par
        {\footnotesize (d) Proposed method (regression)}
    \end{minipage}
    \caption{Control histories of the 2000 Monte Carlo scenarios of the double-integrator problem for the conventional methods and the two policies of the proposed method.}
    \label{fig:dip_mc_control}
\end{figure}

Monte Carlo simulations evaluate the robustness, fuel efficiency, and robust optimality of the proposed method through the empirical cumulative distribution functions (CDFs) and the expected values of the terminal cost, the fuel, and the objective function.
All methods use the same 2000 scenarios sampled from the transition probabilities in Table~\ref{tab:dip_parameter_settings}.
The conventional methods re-optimize the control online at every stage after the first safe-mode event in each scenario.
The dynamics of Eq.~\eqref{eq:dyn_double_integrator} propagate each scenario with the control input and its predetermined safe-mode sequence.
The forced coast with the duty cycle optimizes the control input under the 90\% upper bound until the first safe-mode event.
Each re-optimization after the first safe-mode event applies the 100\% duty cycle to its first stage, where the mode is already observed, and the 90\% duty cycle to the remaining stages.
Each re-optimization keeps the forced coast at stage 34 only if the first safe-mode event occurs before stage 30.
A later safe-mode event leaves too little time to re-plan a forced coast in actual operations, so the re-optimization then omits the forced coast.
The proposed method determines the command with two policies.
The online re-optimization of Appendix~\ref{sec:policy_reopt} re-solves the deterministic problem at every stage in nominal mode, whereas the affine function (regression) of Appendix~\ref{sec:policy_affine} performs no optimization during propagation.
Figure~\ref{fig:dip_mc_control} shows the control histories of each method.

\begin{figure}[H]
    \centering
    \includegraphics[width=0.5\linewidth]{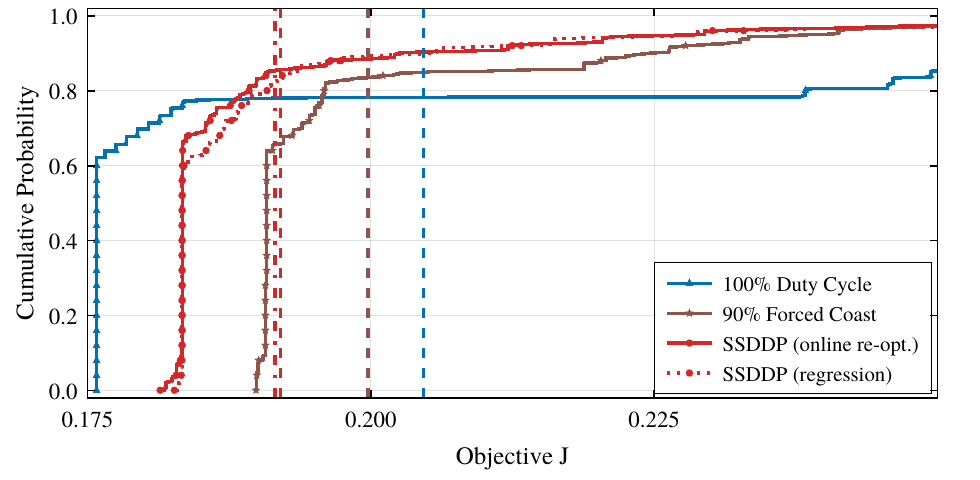}
    \par
    {\footnotesize (a) Objective function $J$}
    \par\vspace{0.5em}
    \includegraphics[width=0.5\linewidth]{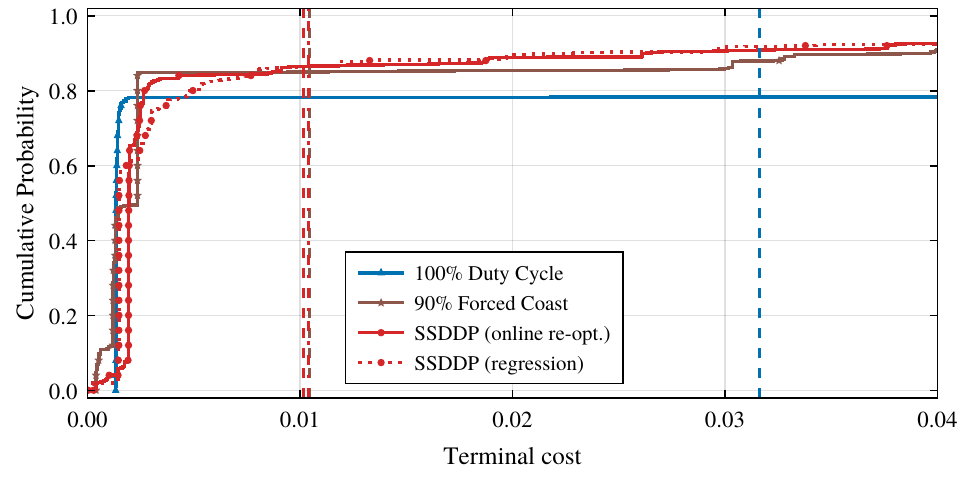}
    \par
    {\footnotesize (b) Terminal cost $\|\bm{x}_N - \bm{x}_f\|^{2}$}
    \par\vspace{0.5em}
    \includegraphics[width=0.5\linewidth]{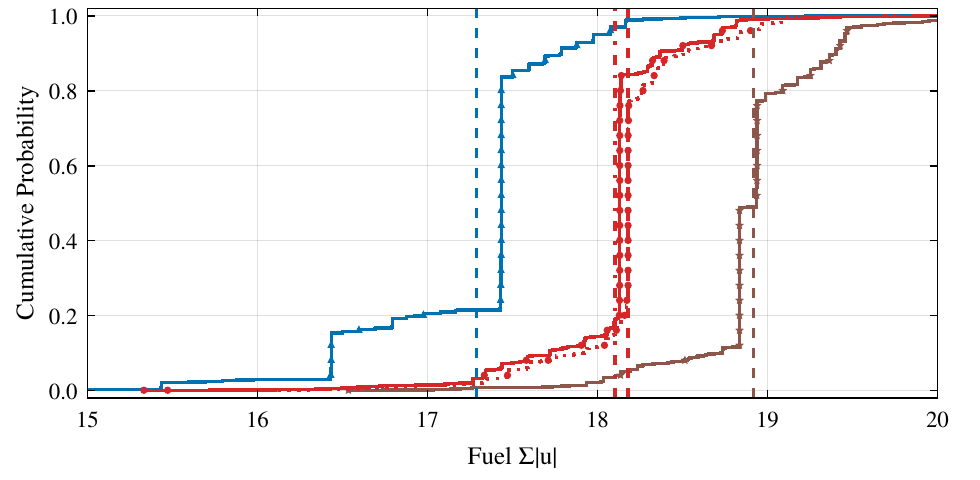}
    \par
    {\footnotesize (c) Fuel $\sum_k|u_k|$}
    \caption{Empirical CDFs of (a) the objective function, (b) the terminal cost, and (c) the fuel for 2000 Monte Carlo scenarios of the double-integrator problem.}
    \label{fig:dip_cdf}
\end{figure}

Figure~\ref{fig:dip_cdf} shows the CDFs of the objective function, the terminal cost, and the fuel, which measure the robust optimality, robustness, and fuel efficiency of each method, respectively.
The vertical dashed lines mark the expected values.
The CDF of the objective function (Fig.~\ref{fig:dip_cdf}(a)) shows that the proposed method has the lowest cost of the three methods.
The CDF of the terminal cost (Fig.~\ref{fig:dip_cdf}(b)) shows that the 100\% duty cycle cannot recover from MTEs, the forced coast with the 90\% duty cycle recovers at a high cost, and the proposed method recovers at a low cost.
The low recovery cost makes the proposed method the most robust of the three.
The CDF of the fuel (Fig.~\ref{fig:dip_cdf}(c)) shows that the proposed method consumes less fuel than the conventional methods with a margin but more than the fuel-minimum solution.

These CDFs show that the proposed method achieves a balance between robustness and fuel efficiency that the conventional methods fail to reach.
Manual tuning of the margin $r$ and the coast-arc start stage $t$ can improve the conventional methods, whereas the proposed method derives the margin directly from the safe-mode statistics without such tuning.

\begin{figure}[H]
    \centering
    \includegraphics[width=\linewidth]{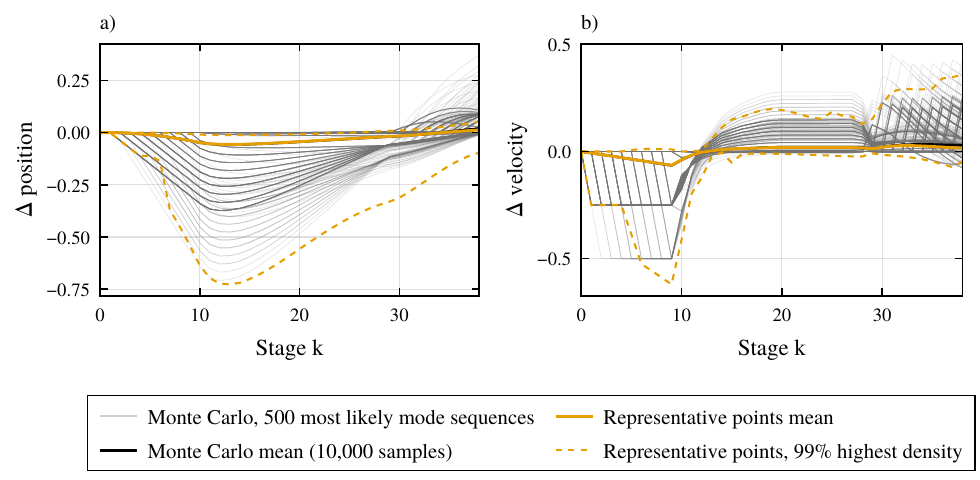}
    \caption{Time histories of (a) the position deviation and (b) the velocity deviation of the 10000 Monte Carlo samples and the representative points for the double-integrator problem.}
    \label{fig:dip_dist}
\end{figure}

Figure~\ref{fig:dip_dist} compares the time histories of the state deviations between the Monte Carlo samples and the representative points.
The Monte Carlo samples follow a non-Gaussian, asymmetric distribution.
These samples largely fall within the 99\% highest-density region of the representative points.
This result suggests that the aPC approximation can generate representative points that cover such a distribution.

\subsection{Frequent MTEs}
\label{sec:dip_ablation}
\begin{figure}[H]
    \centering
    \begin{minipage}[t]{0.49\textwidth}
        \centering
        \includegraphics[width=\linewidth]{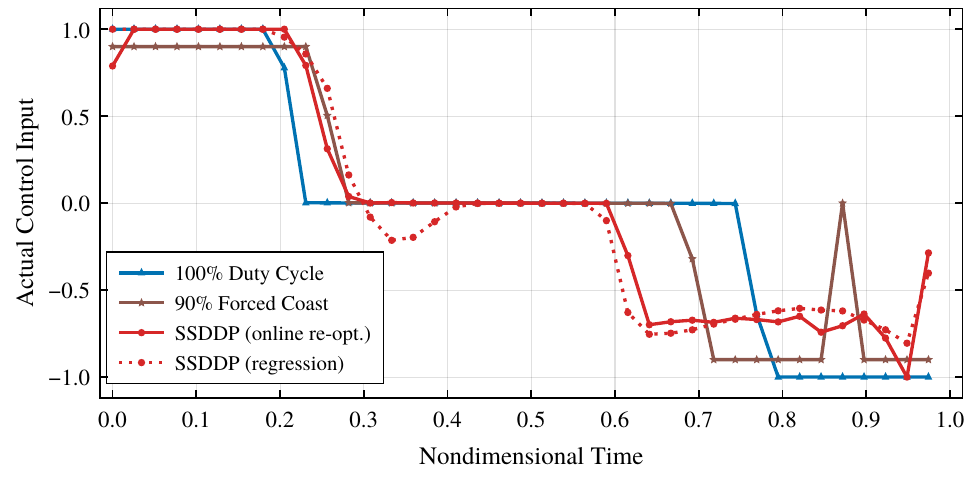}
        \par
        {\footnotesize (a) Nominal control inputs}
    \end{minipage}
    \hfill
    \begin{minipage}[t]{0.49\textwidth}
        \centering
        \includegraphics[width=\linewidth]{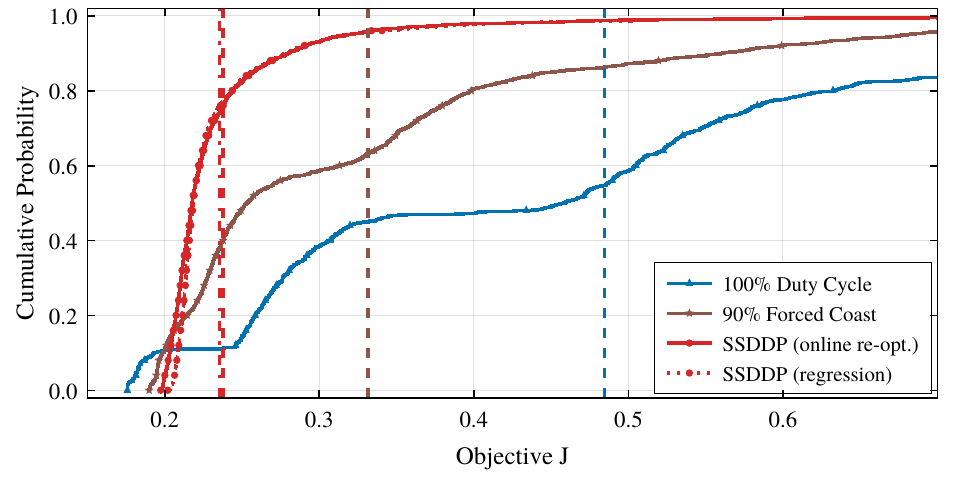}
        \par
        {\footnotesize (b) Objective function $J$}
    \end{minipage}
    \par\vspace{0.5em}
    \begin{minipage}[t]{0.49\textwidth}
        \centering
        \includegraphics[width=\linewidth]{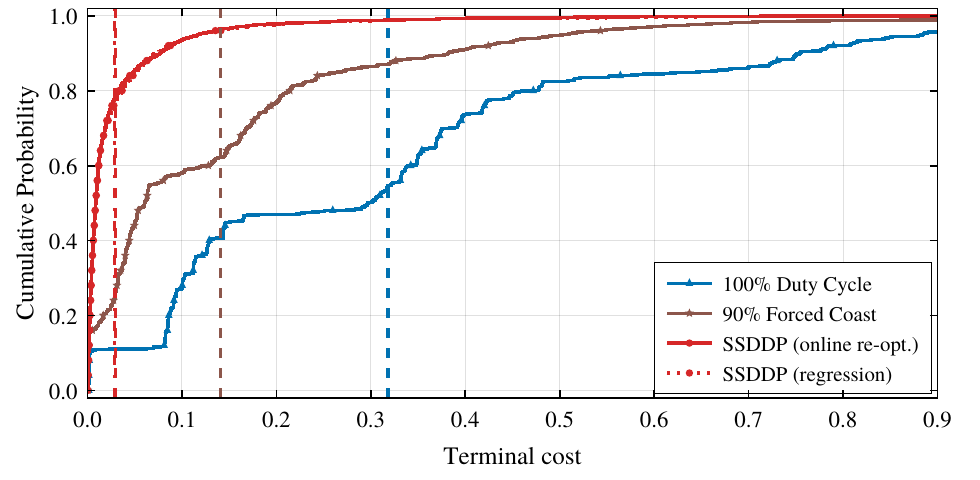}
        \par
        {\footnotesize (c) Terminal cost $\|\bm{x}_N - \bm{x}_f\|^{2}$}
    \end{minipage}
    \hfill
    \begin{minipage}[t]{0.49\textwidth}
        \centering
        \includegraphics[width=\linewidth]{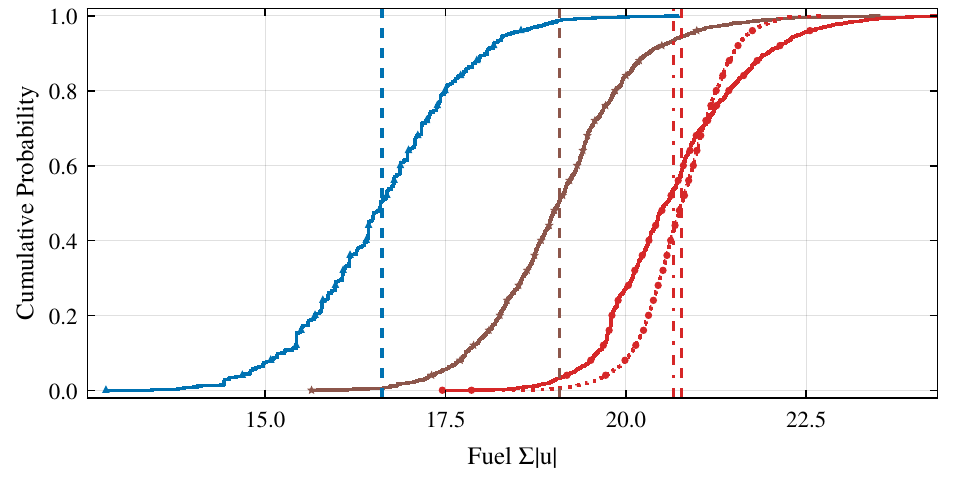}
        \par
        {\footnotesize (d) Fuel $\sum_k|u_k|$}
    \end{minipage}
    \caption{Double-integrator problem with frequent MTEs: (a) nominal control inputs and empirical CDFs of (b) the objective function, (c) the terminal cost, and (d) the fuel for 2000 Monte Carlo scenarios.}
    \label{fig:dip_origin_setup}
\end{figure}

\begin{figure}[H]
    \centering
    \includegraphics[width=\linewidth]{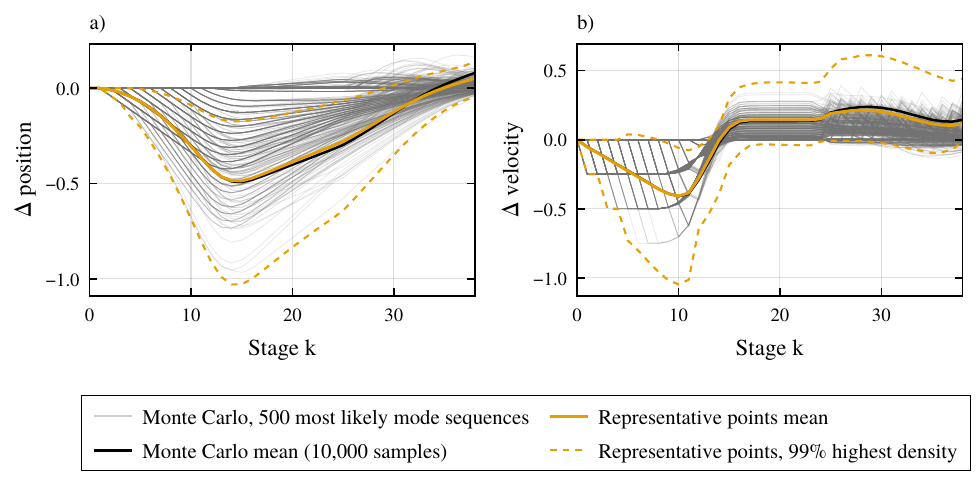}
    \caption{Time histories of (a) the position deviation and (b) the velocity deviation of the 10000 Monte Carlo samples and the representative points for the double-integrator problem with frequent MTEs.}
    \label{fig:dip_origin_dist}
\end{figure}

MTEs arise from diverse causes other than safe mode, so the actual rate of MTEs exceeds the rate of safe-mode events.
This subsection therefore tests the proposed method under a more conservative condition, which also represents a spacecraft with a less reliable system: transition probabilities that cause more frequent MTEs.
The probabilities $P_{\mathrm{NS}} = 0.21$ and $P_{\mathrm{SN}} = 1.0$ cause about seven MTEs on average over the $N$ stages.
The nominal control in Fig.~\ref{fig:dip_origin_setup}(a) shows that the proposed method automatically derives the optimal margin: it reduces the thrust in the deceleration arc, as the duty cycle does, and in the final stage to secure a margin against thrust loss, as the forced coast does.
The CDF of the objective function (Fig.~\ref{fig:dip_origin_setup}(b)) shows that the proposed method again has the lowest cost of the three methods.
The CDFs of the terminal cost (Fig.~\ref{fig:dip_origin_setup}(c)) and the fuel (Fig.~\ref{fig:dip_origin_setup}(d)) show that the proposed method consumes more fuel than the forced coast but achieves a lower terminal cost.
These results suggest that the proposed method sacrifices fuel efficiency to secure robustness when MTEs occur more frequently.
Figure~\ref{fig:dip_origin_dist} shows that the Monte Carlo samples largely fall within the 99\% highest-density region of the representative points, as in Fig.~\ref{fig:dip_dist}.
This result suggests that the representative points capture the distribution even under different transition probabilities.

 \section{Planar Earth--Mars Transfer Problem}
\label{sec:tbp_result}
This section applies the proposed method to the planar Earth--Mars transfer problem and examines its robustness and fuel efficiency under nonlinear  dynamics.
The spacecraft performs a low-thrust rendezvous from Earth to Mars orbit under heliocentric two-body dynamics.

\subsection{Problem Setting}
\label{sec:tbp_setup}
The state $\boldsymbol{x}_k = [\boldsymbol{r}_k^{\top},\ \dot{\boldsymbol{r}}_k^{\top}]^{\top} \in \mathbb{R}^{4}$ consists of the heliocentric position and velocity in an inertial Cartesian frame.
The control input $\boldsymbol{u}_k = s_k\boldsymbol{v}_k \in \mathbb{R}^{2}$ is the thrust acceleration normalized by the reference thrust acceleration $a_T$, where $\boldsymbol{v}_k$ is the command and $s_k \in \{0,1\}$ is the mode.

The resampling operator of Section~\ref{sec:deterministic_dynamics} maps the post-branching points to the planar equinoctial elements~\cite{Aziz2019} before the whitening of Eq.~\eqref{eq:modewise_whitening} and maps the resampled points back to the Cartesian state.
Coasting along a Keplerian orbit shears the distribution of the points in Cartesian coordinates, whereas the distribution in the element space stays closer to Gaussian, so the element space improves the accuracy of the aPC representative points at resampling.
The elements $\boldsymbol{y} = [p,\ f,\ g,\ L]^{\top}$ are the semi-latus rectum, the two components of the eccentricity vector, and the true longitude:
\begin{equation}
    p = \frac{h^{2}}{\mu},
    \qquad
    f = \frac{h\,\dot{r}_{y}}{\mu} - \frac{r_{x}}{\|\boldsymbol{r}\|},
    \qquad
    g = -\frac{h\,\dot{r}_{x}}{\mu} - \frac{r_{y}}{\|\boldsymbol{r}\|},
    \qquad
    L = \operatorname{atan2}\left(r_{y},\ r_{x}\right)
    \label{eq:tbp_equinoctial}
\end{equation}
where $h = r_{x}\dot{r}_{y} - r_{y}\dot{r}_{x}$ is the specific angular momentum and $\mu$ is the gravitational parameter of the Sun.
The inverse map recovers the Cartesian state as
\begin{equation}
    \boldsymbol{r}
    =
    \frac{p}{1 + f\cos L + g\sin L}
    \begin{bmatrix}
        \cos L \\ \sin L
    \end{bmatrix},
    \qquad
    \dot{\boldsymbol{r}}
    =
    \sqrt{\frac{\mu}{p}}
    \begin{bmatrix}
        -\left(\sin L + g\right) \\ \cos L + f
    \end{bmatrix}
    \label{eq:tbp_equinoctial_inverse}
\end{equation}
Integration of the two-body equation of motion with constant thrust over each stage gives the nondimensional discrete-time dynamics, with $10^{9}$\,km as the unit of length and $10^{6}$\,s as the unit of time.

The spacecraft departs from the state of Earth and must reach the state of Mars in Table~\ref{tab:tbp_parameter_settings} after the flight time $T$, which consists of $N$ stages of equal length.
The objective function has the same form as Eqs.~\eqref{eq:objective_double_integrator}--\eqref{eq:terminal_cost}, with $l_k = c_u\sqrt{\|\boldsymbol{u}_k\|^{2} + \varepsilon}$ and $\boldsymbol{Q}_f = \mathrm{diag}(q_r,\ q_r,\ q_v,\ q_v)$ in nondimensional units.
The DDP of Section~\ref{sec:proposed_solver} solves the resulting deterministic optimal control problem without the second derivatives of the propagation map, which corresponds to iLQR~\cite{Todorov2005}.

\begin{table}[tb]
    \centering
    \caption{Parameter settings of the planar Earth--Mars transfer problem (quantities without units are nondimensional).}
    \label{tab:tbp_parameter_settings}
    \footnotesize
    \setlength{\tabcolsep}{4pt}
    \begin{tabular}{@{}lcl@{}}
        \hline
        Item                                 & Symbol                     & Value                                      \\
        \hline
        Number of stages                     & $N$                    & 39                                         \\
        Stage length (day)                   & $\Delta t$                 & 8.943                                      \\
        Flight time (day)                    & $T$                        & 348.79                                     \\
        Gravitational parameter of the Sun (km$^{3}$/s$^{2}$)   & $\mu$                    & $1.327124400\times10^{11}$                 \\
        Maximum thrust acceleration (m/s$^{2}$)          & $a_T u_{\mathrm{UB}}$      & $1\times10^{-3}$                           \\
        Initial position (km)                & $\boldsymbol{r}_{0}$       & $\begin{bmatrix}-140699693\\-51614428\end{bmatrix}$ \\
        Initial velocity (km/s)              & $\dot{\boldsymbol{r}}_{0}$ & $\begin{bmatrix}9.774596\\-28.07828\end{bmatrix}$ \\
        Target position (km)                 & $\boldsymbol{r}_{f}$       & $\begin{bmatrix}-172682023\\176959469\end{bmatrix}$ \\
        Target velocity (km/s)               & $\dot{\boldsymbol{r}}_{f}$ & $\begin{bmatrix}-16.427384\\-14.860506\end{bmatrix}$ \\
        Control weight                       & $c_{u}$                    & 1.0                                        \\
        Terminal weights (position, velocity)  & $q_{r},\ q_{v}$            & $10^{5},\ 10^{6}$                          \\
        Smoothing parameter                  & $\varepsilon$              & $10^{-10}$                                 \\
        Transition probability (nominal $\to$ safe)      & $P_{\mathrm{NS}}$                   & 0.03552                                     \\
        Transition probability (safe $\to$ safe)         & $P_{\mathrm{SS}}$                   & 0.02138                       \\
        First resampling stage               & $t_b + 1$                  & 5                                          \\
        Level of the quadrature rule         & $l$                        & 1                                          \\
        Covariance regularization constant   & $\epsilon_{\Sigma}$        & $10^{-12}$                                 \\
        \hline
    \end{tabular}
\end{table}

\subsection{Nominal Trajectory and Control}
\label{sec:tbp_nominal}
\begin{figure}[H]
    \centering
    \begin{minipage}[t]{0.49\textwidth}
        \centering
        \includegraphics[width=\linewidth]{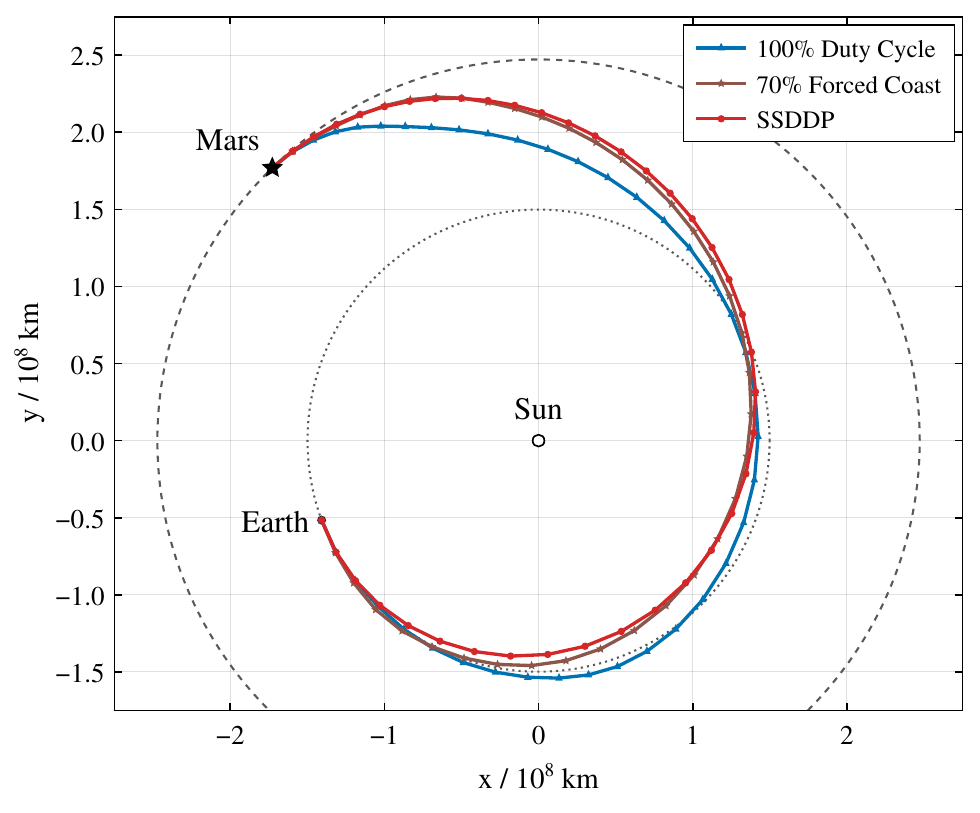}
        \par
        {\footnotesize (a) Nominal trajectories}
    \end{minipage}
    \hfill
    \begin{minipage}[t]{0.49\textwidth}
        \centering
        \includegraphics[width=\linewidth]{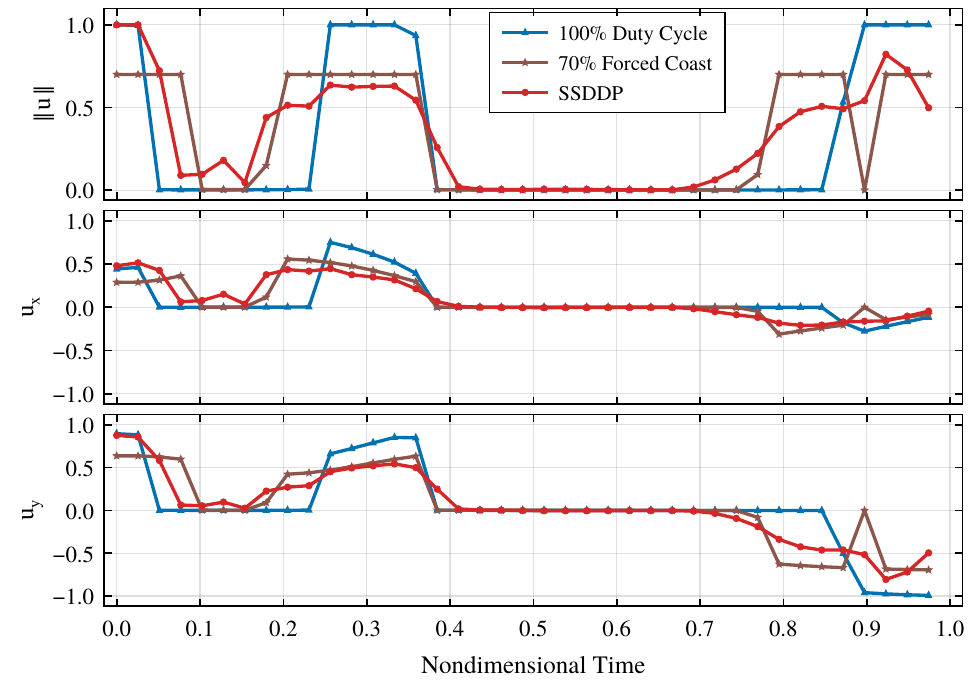}
        \par
        {\footnotesize (b) Nominal thrust profiles}
    \end{minipage}
    \caption{Nominal (a) trajectories and (b) thrust profiles of the planar Earth--Mars transfer problem. The differences among the three trajectories are exaggerated 5 times for clarity.}
    \label{fig:tbp_nominal}
\end{figure}

Figure~\ref{fig:tbp_nominal} compares the nominal trajectories and thrust profiles of the proposed method and the two conventional methods: the 100\% duty cycle and the forced coast with a 70\% duty cycle.
The conventional methods yield bang-bang control with three thrust arcs.
The proposed method also yields three thrust arcs but applies full thrust only from the nondimensional time 0.00 to 0.05.
It keeps the thrust below the bound on the midcourse arc from 0.18 to 0.38, at 44--64\% of the bound, and on the arrival arc from 0.69 to 1.00, at no more than 82\% of the bound, to improve robustness, as the duty cycle does.
It coasts between these two arcs from 0.41 to 0.69.
It also reduces the thrust to 50\% of the bound in the final stage from 0.97 to 1.00, as the forced coast does in stage 35.
The arrival arc also starts earlier than in the conventional methods.
These results imply that the proposed method automatically generates margins similar to those of the duty cycle and the forced coast in a nonlinear problem as well.

\subsection{Monte Carlo Simulation}
\label{sec:tbp_mc}
Monte Carlo simulations evaluate the robustness, fuel efficiency, and robust optimality of the proposed method.
All methods use the same 10000 mode sequences drawn with the transition probabilities in Table~\ref{tab:tbp_parameter_settings}.
The conventional methods re-optimize the control online at every stage after the first safe-mode event, with the duty-cycle rules of Section~\ref{sec:dip_mc}.
The proposed method determines the command with the affine function (regression) of Appendix~\ref{sec:policy_affine}, with $\bm{a}_k \in \mathbb{R}^{2}$ and $\bm{K}_k \in \mathbb{R}^{2 \times 4}$.
It does not re-optimize online because of the computational cost.

\begin{figure}[H]
    \centering
    \begin{minipage}[t]{0.49\textwidth}
        \centering
        \includegraphics[width=\linewidth]{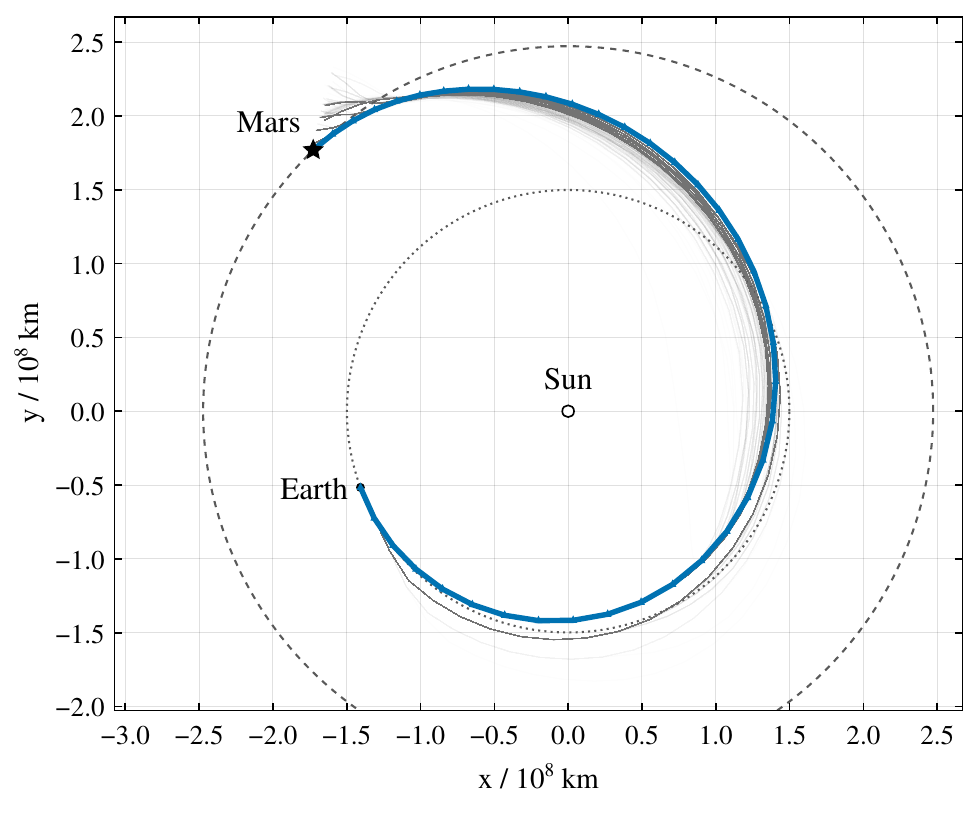}
        \par
        {\footnotesize (a) Trajectories (differences from the nominal trajectory are exaggerated 15 times for clarity)}
    \end{minipage}
    \hfill
    \begin{minipage}[t]{0.49\textwidth}
        \centering
        \includegraphics[width=\linewidth]{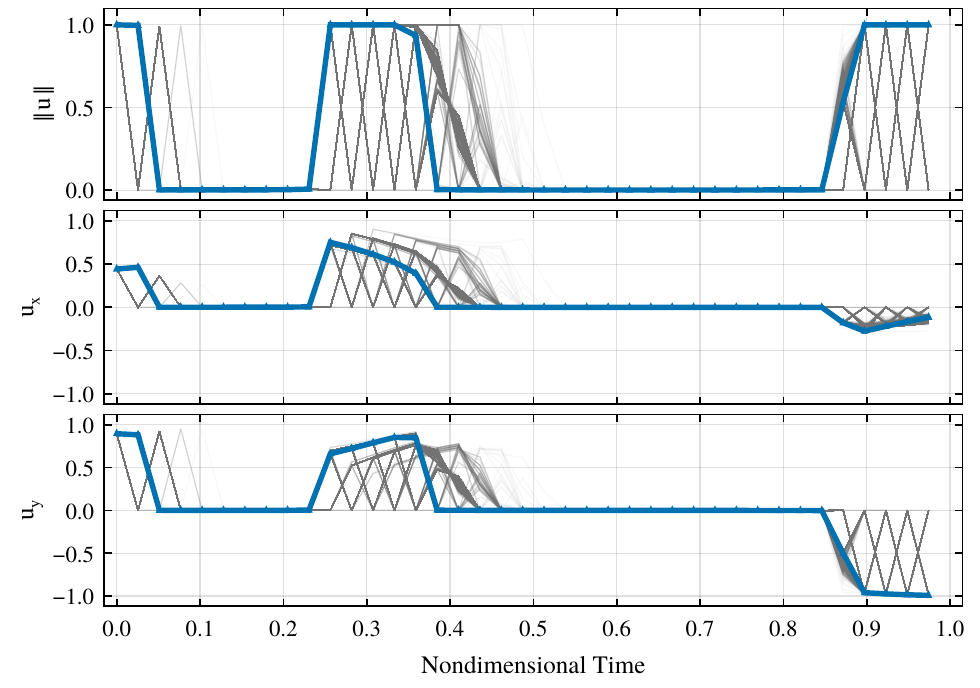}
        \par
        {\footnotesize (b) Thrust histories}
    \end{minipage}
    \caption{Monte Carlo (a) trajectories and (b) thrust histories of the planar Earth--Mars transfer problem for the 100\% duty cycle.}
    \label{fig:tbp_mc_dc}
\end{figure}

\begin{figure}[H]
    \centering
    \begin{minipage}[t]{0.49\textwidth}
        \centering
        \includegraphics[width=\linewidth]{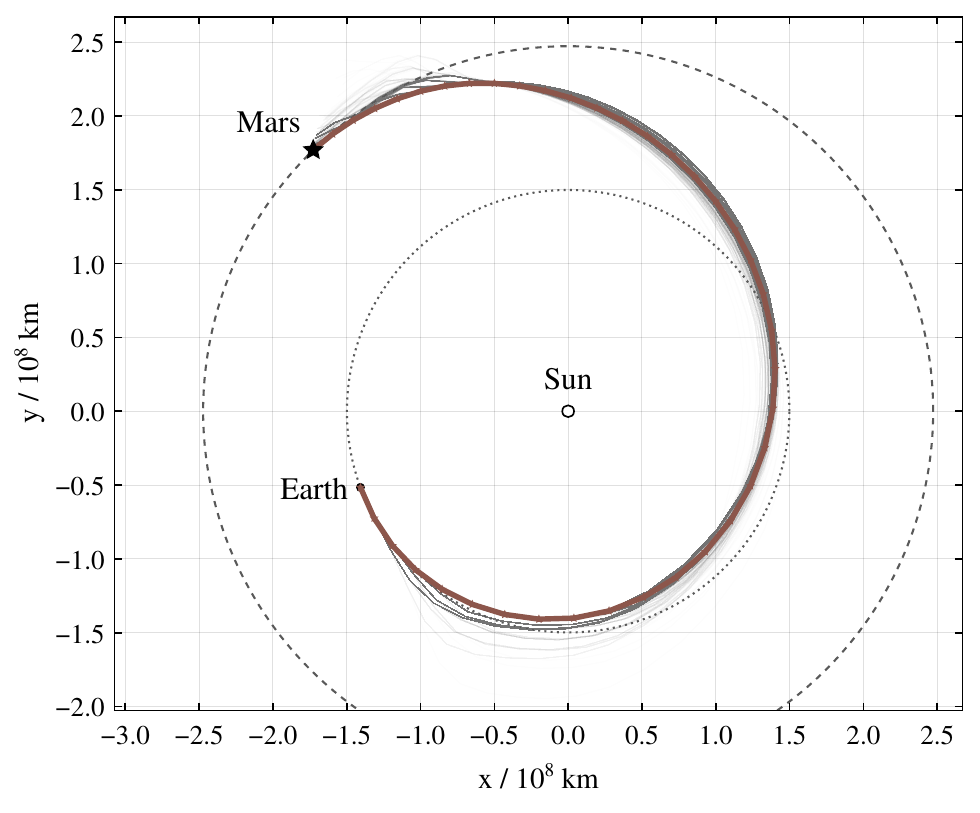}
        \par
        {\footnotesize (a) Trajectories (differences from the nominal trajectory are exaggerated 15 times for clarity)}
    \end{minipage}
    \hfill
    \begin{minipage}[t]{0.49\textwidth}
        \centering
        \includegraphics[width=\linewidth]{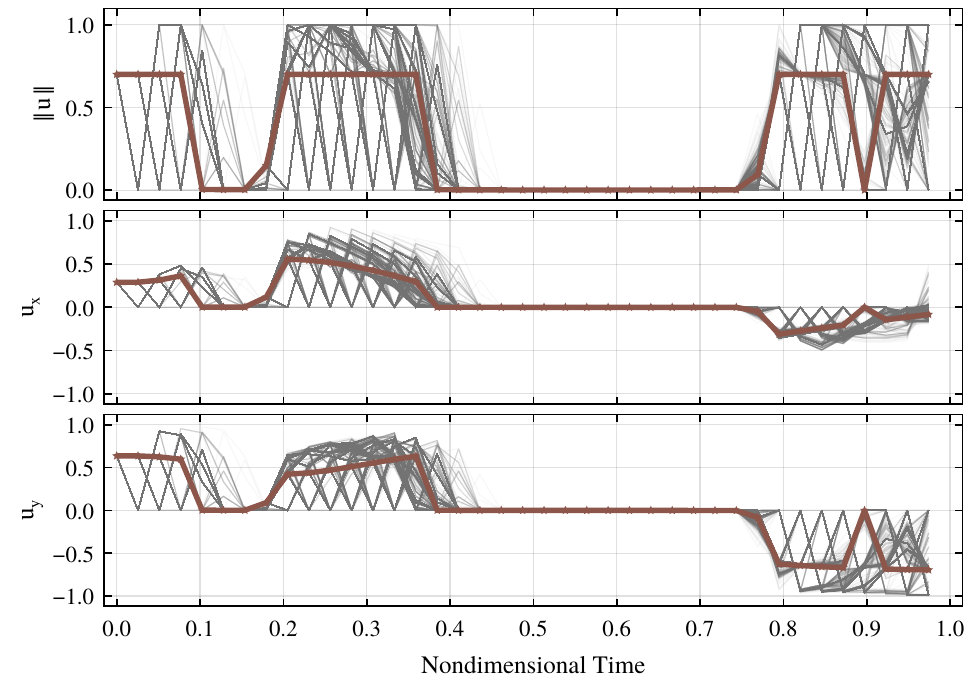}
        \par
        {\footnotesize (b) Thrust histories}
    \end{minipage}
    \caption{Monte Carlo (a) trajectories and (b) thrust histories of the planar Earth--Mars transfer problem for the forced coast $(35, 1, 0.70)$.}
    \label{fig:tbp_mc_fc}
\end{figure}

\begin{figure}[H]
    \centering
    \begin{minipage}[t]{0.49\textwidth}
        \centering
        \includegraphics[width=\linewidth]{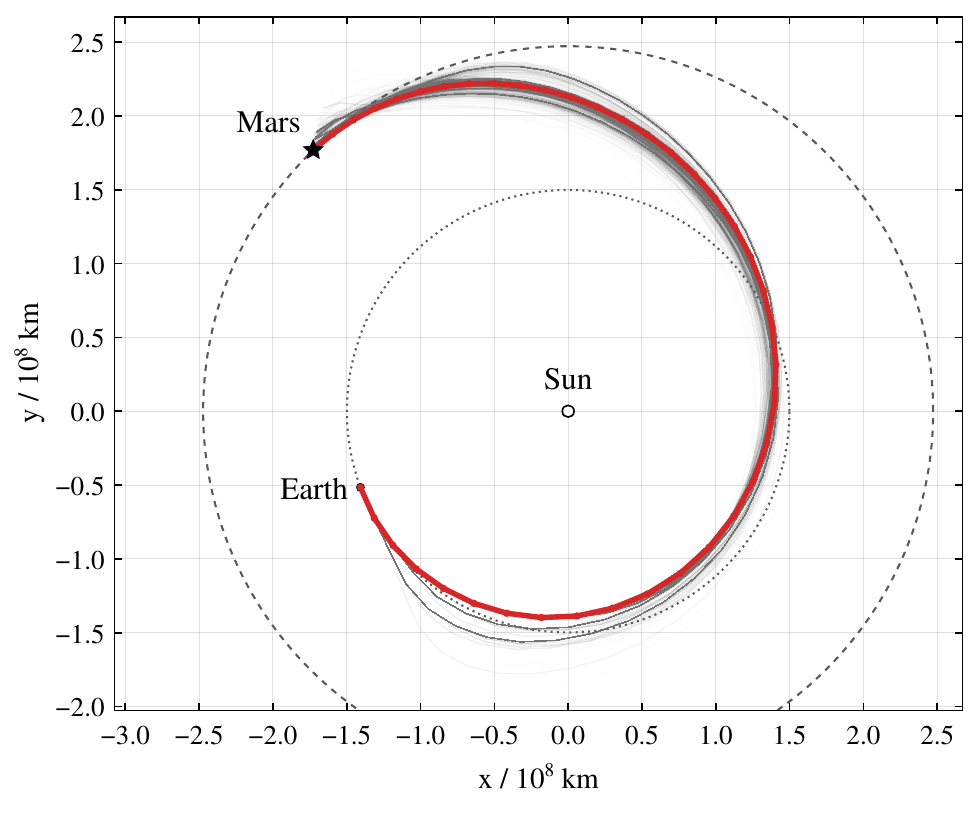}
        \par
        {\footnotesize (a) Trajectories (differences from the nominal trajectory are exaggerated 15 times for clarity)}
    \end{minipage}
    \hfill
    \begin{minipage}[t]{0.49\textwidth}
        \centering
        \includegraphics[width=\linewidth]{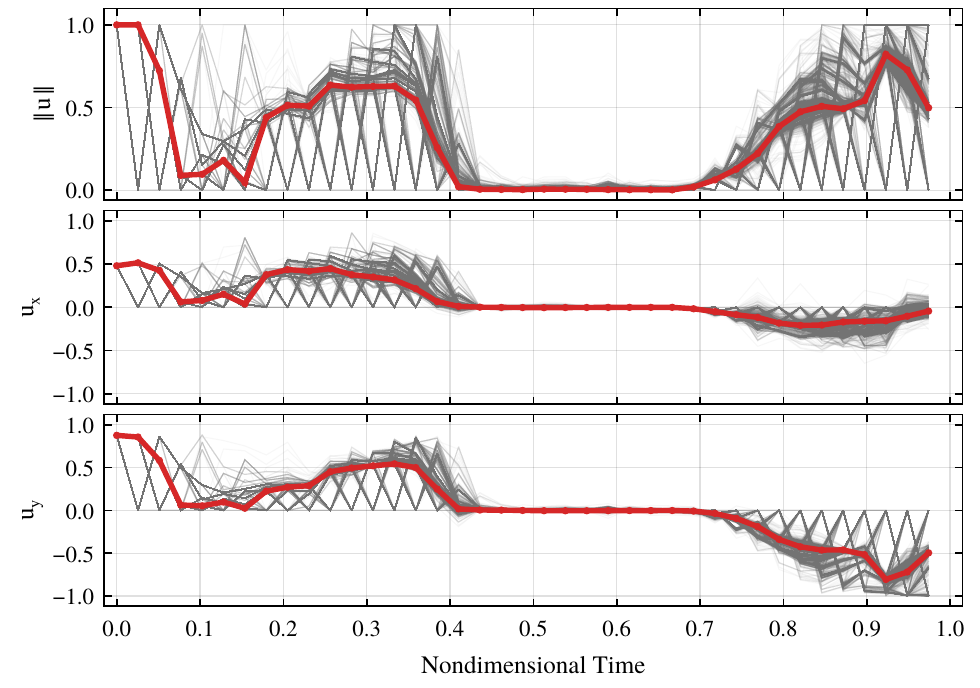}
        \par
        {\footnotesize (b) Thrust histories}
    \end{minipage}
    \caption{Monte Carlo (a) trajectories and (b) thrust histories of the planar Earth--Mars transfer problem for the proposed method.}
    \label{fig:tbp_mc_proposed}
\end{figure}

Figures~\ref{fig:tbp_mc_dc}-\ref{fig:tbp_mc_proposed} show the sample trajectories and thrust histories of each method.
The 100$\%$ duty cycle cannot recover from a safe mode during the arrival arc, so most sample trajectories miss the target.
The 70$\%$ forced coast and the proposed method recover from a safe mode during the arrival arc, so more sample trajectories reach the target.

\begin{figure}[H]
    \centering
    \includegraphics[width=0.5\linewidth]{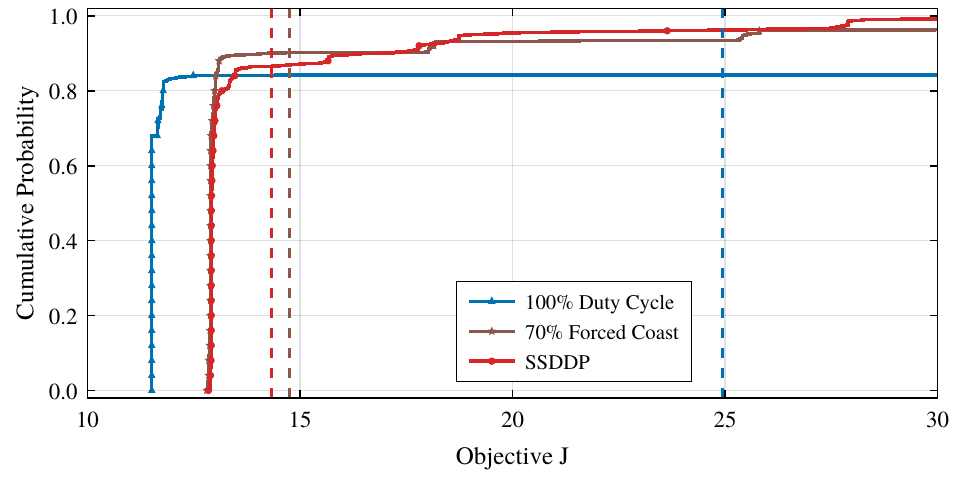}
    \par
    {\footnotesize (a) Objective function $J$}
    \par\vspace{0.5em}
    \includegraphics[width=0.5\linewidth]{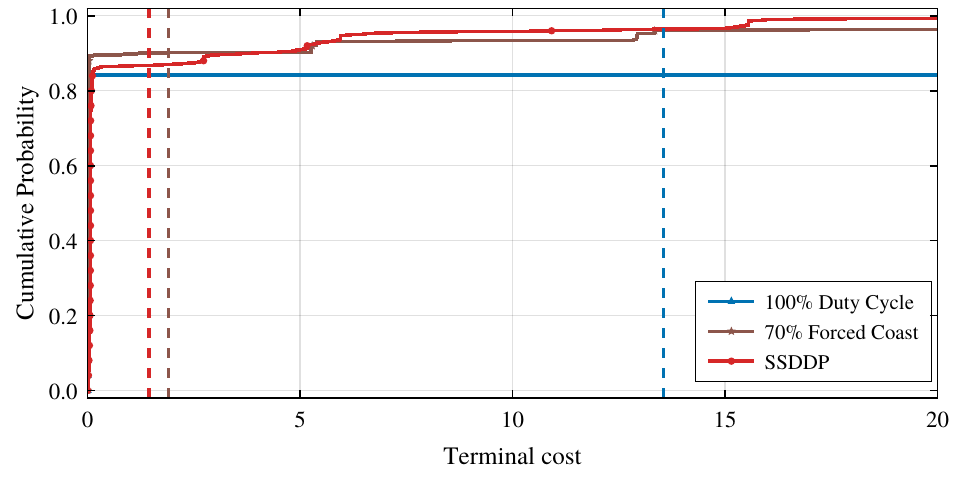}
    \par
    {\footnotesize (b) Terminal cost $\varphi(\bm{x}_N)$}
    \par\vspace{0.5em}
    \includegraphics[width=0.5\linewidth]{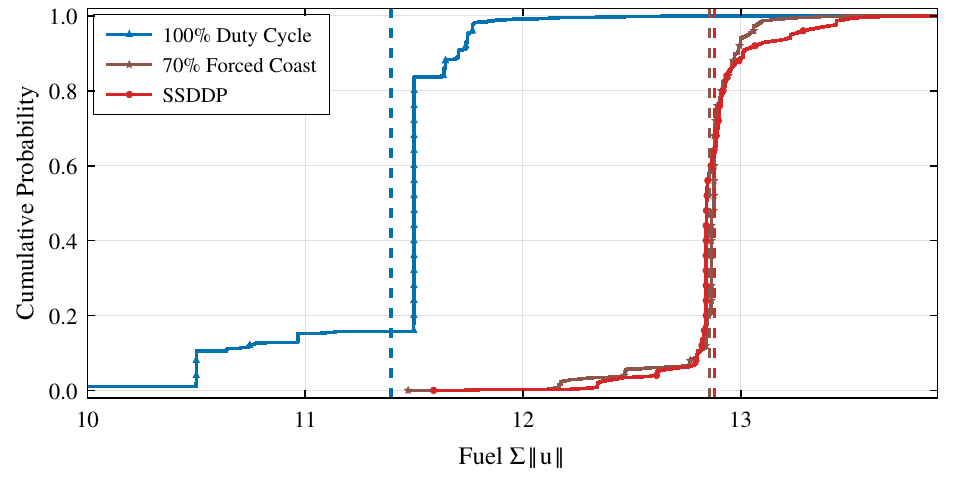}
    \par
    {\footnotesize (c) Fuel $\sum_k\|\bm{u}_k\|$}
    \caption{Empirical CDFs of (a) the objective function, (b) the terminal cost, and (c) the fuel for the Monte Carlo scenarios of the planar Earth--Mars transfer problem.}
    \label{fig:tbp_cdf}
\end{figure}

Figure~\ref{fig:tbp_cdf} shows the CDFs of the objective function, the terminal cost, and the fuel, which measure the robust optimality, robustness, and fuel efficiency of each method, respectively.
The vertical dashed lines mark the expected values.
The CDF of the objective function (Fig.~\ref{fig:tbp_cdf}(a)) shows that the proposed method has the lowest cost.
The CDF of the terminal cost (Fig.~\ref{fig:tbp_cdf}(b)) confirms that the proposed method has enough robustness to reach the target with the forced coast.
The CDF of the fuel (Fig.~\ref{fig:tbp_cdf}(c)) shows that the proposed method consumes same or more fuel than the forced coast.
These results suggest that the proposed method consumes the same fuel as the forced coast but achieves better robustness and robust optimality than the forced coast and the 100$\%$ duty cycle.

The Monte Carlo mean of $J$ exceeds the expected cost on the representative points.
Two factors may cause this gap.
The affine policy of Appendix~\ref{sec:policy_affine} is one factor: it regresses the controls optimized at the representative points on the state, and its regression error enters the Monte Carlo cost but not the cost on the representative points.
The low level of the quadrature rule is the other factor: the rule of level $l = 1$, a tensor-product rule with two points per dimension, cannot reproduce the moments of fourth and higher order.

\begin{figure}[H]
    \centering
    \includegraphics[width=0.8\linewidth]{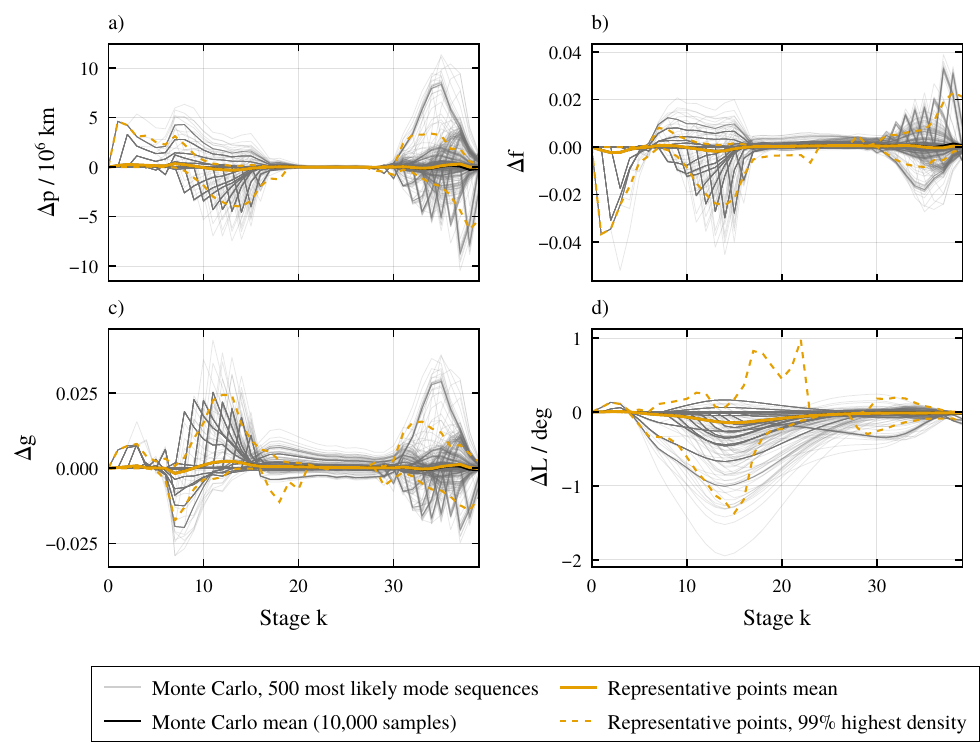}
    \caption{Time histories of the deviations of (a) $p$, (b) $f$, (c) $g$, and (d) $L$ of the 10000 Monte Carlo samples and the representative points for the planar Earth--Mars transfer problem.}
    \label{fig:tbp_dist}
\end{figure}

Figure~\ref{fig:tbp_dist} shows the same comparison as Fig.~\ref{fig:dip_dist}.
The representative points capture the contraction and expansion of the distribution over the stages.
They capture the distribution especially in the early stages, whereas the gap from the samples grows near the terminal condition, where some samples leave the 99\% highest-density region.
The propagation through the nonlinear dynamics may enlarge the approximation error of the representative points.
Increasing the number of representative points incurs an excessive computational cost.
We need to develop methods and point placements that represent higher-order moments with low computational cost.

\subsection{Frequent MTEs}
\label{sec:tbp_frequent}
\begin{figure}[H]
    \centering
    \begin{minipage}[t]{0.49\textwidth}
        \centering
        \includegraphics[width=\linewidth]{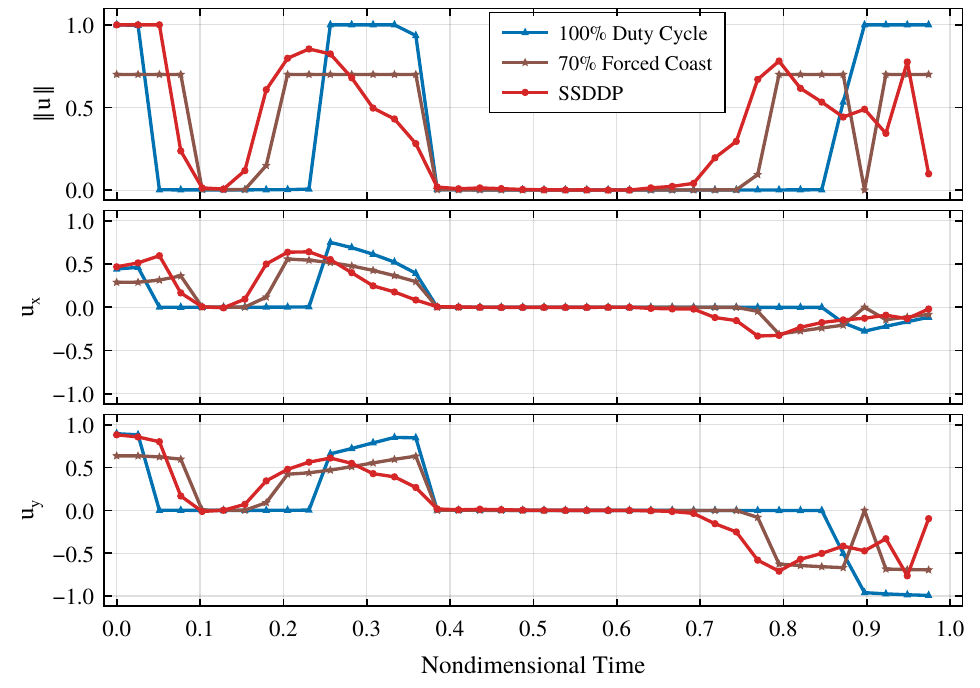}
        \par
        {\footnotesize (a) Nominal thrust profiles}
    \end{minipage}
    \hfill
    \begin{minipage}[t]{0.49\textwidth}
        \centering
        \includegraphics[width=\linewidth]{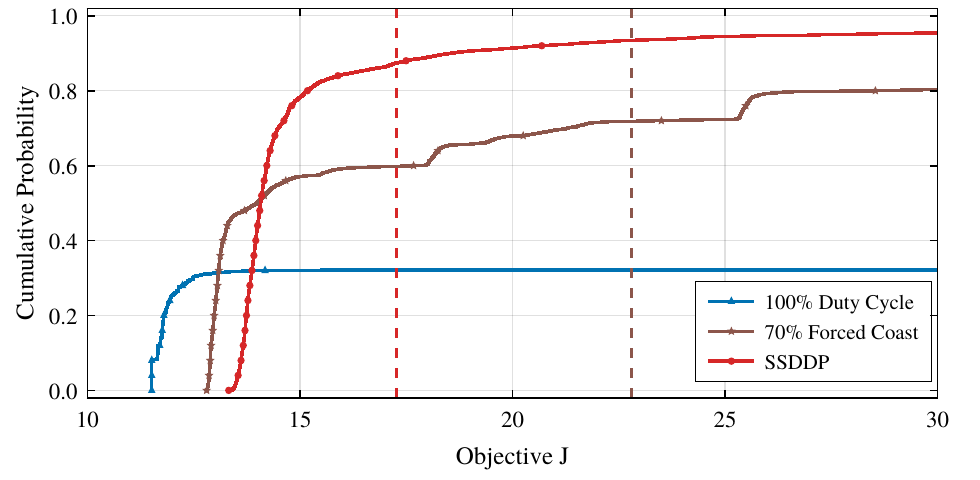}
        \par
        {\footnotesize (b) Objective function $J$}
    \end{minipage}
    \par\vspace{0.5em}
    \begin{minipage}[t]{0.49\textwidth}
        \centering
        \includegraphics[width=\linewidth]{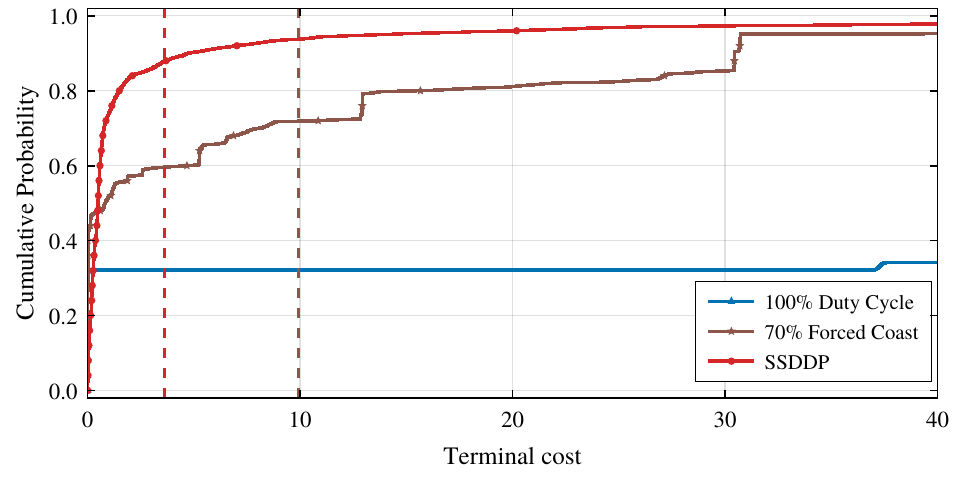}
        \par
        {\footnotesize (c) Terminal cost $\varphi(\bm{x}_N)$}
    \end{minipage}
    \hfill
    \begin{minipage}[t]{0.49\textwidth}
        \centering
        \includegraphics[width=\linewidth]{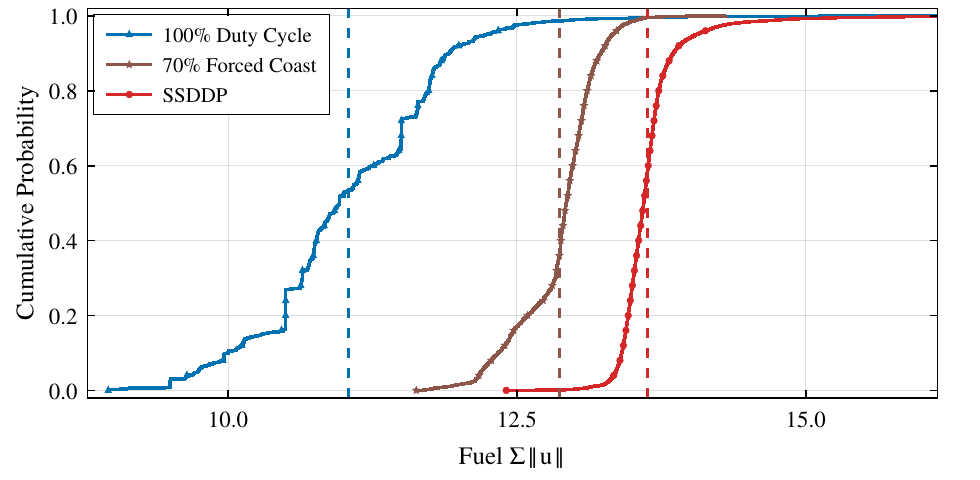}
        \par
        {\footnotesize (d) Fuel $\sum_k\|\bm{u}_k\|$}
    \end{minipage}
    \caption{Planar Earth--Mars transfer problem with frequent MTEs: (a) nominal thrust profiles and empirical CDFs of (b) the objective function, (c) the terminal cost, and (d) the fuel for 10000 Monte Carlo scenarios.}
    \label{fig:tbp_frequent}
\end{figure}

This subsection tests the proposed method under the more conservative condition of Section~\ref{sec:dip_ablation}, whose transition probabilities cause about seven MTEs on average over the $N$ stages.
The nominal thrust profile in Fig.~\ref{fig:tbp_frequent}(a) shows that the proposed method again derives the margin automatically: it keeps the thrust below the bound on the midcourse and arrival arcs, as the duty cycle does, and reduces the thrust in the final stage, as the forced coast does.
The CDF of the objective function (Fig.~\ref{fig:tbp_frequent}(b)) shows that the proposed method has the lowest cost in the upper half of the distribution.
The CDF of the terminal cost (Fig.~\ref{fig:tbp_frequent}(c)) shows that the 100\% duty cycle misses the target in most scenarios and the forced coast spreads its terminal cost widely, whereas the proposed method keeps the terminal cost small in most scenarios.
The CDF of the fuel (Fig.~\ref{fig:tbp_frequent}(d)) shows that the proposed method consumes more fuel than both conventional methods.
These results agree with those of Section~\ref{sec:dip_ablation}: the proposed method sacrifices fuel efficiency to secure robustness when MTEs occur more frequently.

\begin{figure}[H]
    \centering
    \includegraphics[width=0.8\linewidth]{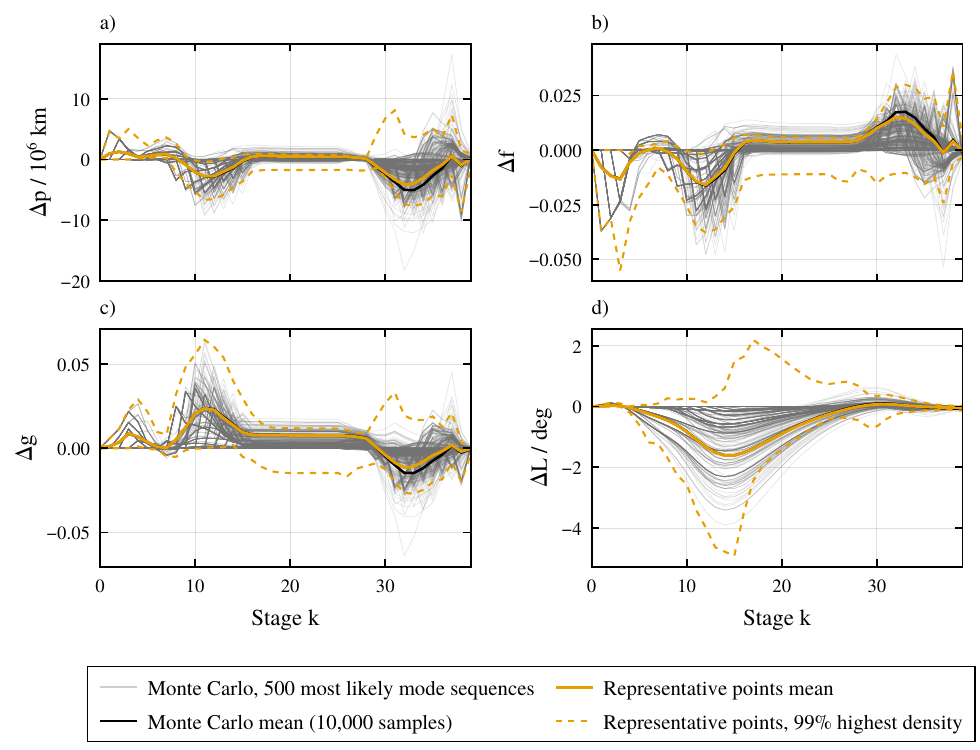}
    \caption{Time histories of the deviations of (a) $p$, (b) $f$, (c) $g$, and (d) $L$ of the 10000 Monte Carlo samples and the representative points for the planar Earth--Mars transfer problem with frequent MTEs.}
    \label{fig:tbp_frequent_dist}
\end{figure}

Figure~\ref{fig:tbp_frequent_dist} shows the same trend as Fig.~\ref{fig:tbp_dist}: the representative points capture the shape of the distribution in the early stages, whereas the error grows near the terminal condition, where some samples leave the 99\% highest-density region.

 \section{Conclusion}
\label{sec:conclusion}
This paper proposes a stochastic low-thrust trajectory optimization method for multiple missed-thrust events.
The method represents the distribution of the state and control variables with a finite number of representative points by the arbitrary polynomial chaos approximation.
This representation avoids the curse of dimensionality in the stochastic optimal control problem.
The results of the double-integrator and earth-to-Mars transfer problems show that the proposed method is more robust and optimal than the conventional methods without any margin specified by the designer.
The optimized nominal control reduces the thrust in the deceleration arc, as the duty cycle does, and in the final stage, as the forced coast does. \section*{Acknowledgments}
This work was supported by the Japan Society for the Promotion of Science KAKENHI grant number 25K03123 and Independent Researcher Start-up Grants of the Nakajima foundation.
The authors used Claude (Anthropic) to improve the language of this manuscript. The authors reviewed and edited the output and take full responsibility for the content.
 \appendix
\renewcommand{\thesection}{\Alph{section}}
\titleformat{\section}{\large\bfseries\singlespacing\centering}{Appendix~\thesection:\space}{0pt}{#1}[]
\section{Evaluation of the Markov Jump Process}
\label{sec:markov_jump_process}
This appendix examines whether the Markov jump process of Section~\ref{sec:stochastic_safe_mode} reproduces the mode probability of the safe-mode data.
An alternating renewal process (ARP)~\cite{Whitt2013ARP} describes the mode switching without the exponential assumption: the nominal-mode duration $U$ and the safe-mode duration $D$ follow arbitrary distributions.
The ARP gives no transition probabilities between the modes, which the stage-wise propagation of Eq.~\eqref{eq:mode_probability_propagation} requires.
This study therefore uses the Markov jump process and compares its mode probability with that of the ARP.

The long-run probability of the nominal mode in the ARP depends only on the means of the durations, not on the shapes of their distributions~\cite{Whitt2013ARP}:
\begin{equation}
  P_\mathrm{N}^{\infty} \coloneq \lim_{t\to\infty} \Pr\{X(t)=\mathrm{N}\}
  = \frac{\mathbb{E}[U]}{\mathbb{E}[U]+\mathbb{E}[D]}
  \label{eq:longrun_limit}
\end{equation}
where $X(t)$ is the mode at time $t$.

The two-state Markov jump process has the generator
\begin{equation}
  \bm{Q} =
  \begin{pmatrix}
    -\lambda_U & \lambda_U \\
    \lambda_D  & -\lambda_D
  \end{pmatrix}
\end{equation}
The stationary distribution $\bm{\pi} = (\pi_\mathrm{N}, \pi_\mathrm{S})$ satisfies $\bm{\pi}\bm{Q} = \bm{0}$ and $\pi_\mathrm{N}+\pi_\mathrm{S}=1$, which yields
\begin{equation}
  \pi_\mathrm{N} = \frac{\lambda_D}{\lambda_U+\lambda_D},
  \qquad
  \pi_\mathrm{S} = \frac{\lambda_U}{\lambda_U+\lambda_D}
  \label{eq:mjp_stationary}
\end{equation}
The maximum likelihood estimate of the rate of an exponential distribution is the reciprocal of the sample mean, so the rates in Table~\ref{tab:exp_parameters} satisfy $1/\lambda_U = \mathbb{E}[U]$ and $1/\lambda_D = \mathbb{E}[D]$ for the sample means of the data.
Substitution of these relations into Eq.~\eqref{eq:mjp_stationary} gives
\begin{equation}
  \pi_\mathrm{N} = \frac{1/\lambda_U}{1/\lambda_U + 1/\lambda_D} = \frac{\mathbb{E}[U]}{\mathbb{E}[U]+\mathbb{E}[D]} = P_\mathrm{N}^{\infty}
  \label{eq:longrun_exp}
\end{equation}
The Markov jump process fitted by maximum likelihood therefore reproduces the long-run mode probability of the ARP exactly, whatever the distributions of $U$ and $D$ are.

\section{Least-Squares Affine Approximation}
\label{sec:policy_affine}
The affine policy fits an affine function of the state to the optimized commands of the representative points:
\begin{align}
    \bm{v}_k
    & =
    \bm{a}_k + \bm{K}_k\left(\bm{x}_k - \bar{\bm{x}}_k\right)
    \label{eq:policy_affine}
    \\
    \left(\bm{a}_k,\ \bm{K}_k\right)
    & =
    \mathop{\mathrm{arg\,min}}_{\bm{a},\,\bm{K}}
    \sum_{r \in \mathcal{I}_k}
    \mathcal{W}_k^{(r)}
    \nonumber \\
    & \quad \times
    \left\|
        \bm{\mathcal{V}}_k^{(r)} - \bm{a} - \bm{K}\left(\bm{\mathcal{X}}_k^{(r)} - \bar{\bm{x}}_k\right)
    \right\|^{2}
    \label{eq:policy_regression}
\end{align}
where $\mathcal{I}_k$ is the index set of the representative points in the same mode as the realized mode at stage $k$,
$\bar{\bm{x}}_k = \sum_{r \in \mathcal{I}_k} \mathcal{W}_k^{(r)} \bm{\mathcal{X}}_k^{(r)} \big/ \sum_{r \in \mathcal{I}_k} \mathcal{W}_k^{(r)}$ is their probability-weighted mean,
and $\bm{a}_k \in \mathbb{R}^{n_u}$ and $\bm{K}_k \in \mathbb{R}^{n_u \times n_x}$ are the coefficients.
Equation~\eqref{eq:policy_regression} minimizes the probability-weighted squared error between the optimized commands and the affine function.
The policy scales the command down to the thrust bound when $\|\bm{v}_k\| > u_{\mathrm{UB}}$.
The affine function is defined for every state and requires no optimization during propagation.

\section{Re-Optimization}
\label{sec:policy_reopt}
The re-optimization policy re-solves the optimal control problem of Eq.~\eqref{eq:deterministic_ocp} at every stage in nominal mode and applies only the first command of the new solution.
The problem at stage $k$ covers the remaining stages $j = k, \dots, N-1$.
The problem applies the 100\% thrust bound at stage $k$ and the duty-cycle bound $r u_{\mathrm{UB}}$ at the remaining stages, because the mode at stage $k$ is already observed.
The policy solves nothing in safe mode, because the thrust is zero regardless of the command.
This policy gives a command that is optimal for the realized state, but each stage requires one DDP solution.
The Earth--Mars example uses only the affine policy because of this computational cost.

\bibliography{refs}

\end{document}